%% file: main.tex
\documentclass[11pt,a4paper]{article}

\usepackage[T1]{fontenc}
\usepackage[utf8]{inputenc}
\usepackage{lmodern}
\usepackage{microtype}
\usepackage{placeins}

\usepackage[margin=1in]{geometry}

\usepackage{amsmath,amssymb,amsfonts}
\usepackage{amsthm}
\usepackage{mathtools}
\usepackage{bm}

\usepackage{graphicx}
\usepackage{booktabs}
\usepackage{tabularx}
\usepackage{longtable}

\usepackage{algorithm}
\usepackage{algpseudocode}

\usepackage[round,authoryear]{natbib}
\usepackage[hidelinks]{hyperref}
\usepackage[nameinlink,noabbrev]{cleveref}

\usepackage{xcolor}

\newcommand{\imad}[1]{\textcolor{black}{[{\em {\bf Imad:} #1}]}}

\newcommand{\eqdef}{\coloneqq}
\theoremstyle{plain}
\newtheorem{theorem}{Theorem}[section]
\newtheorem{lemma}[theorem]{Lemma}
\newtheorem{proposition}[theorem]{Proposition}
\newtheorem{corollary}[theorem]{Corollary}

\theoremstyle{definition}
\newtheorem{assumption}[theorem]{Assumption}
\newtheorem{definition}[theorem]{Definition}

\theoremstyle{remark}

\usepackage{mdframed}
\newcommand{\myNum}[1]{(\emph{#1})}
\newcommand{\smartparagraph}[1]{\vspace{1pt} \noindent {\bf #1}}
\usepackage{color} 
\usepackage{soul} 

\title{
Regularized Newton Method with Compressed Hessians and a Global ${O(k^{-2})}$ Convergence Rate
}

\author{
  El Houcine Bergou\textsuperscript{1}
  \quad Imad Kissami\textsuperscript{1}
  \quad Akiko Takeda\textsuperscript{2}
  \quad Peter Richt\'arik\textsuperscript{3}
  \\[1em]
  \small \textsuperscript{1} Mohammed VI Polytechnic University (UM6P)\\
  \small \textsuperscript{2} The University of Tokyo\\
  \small \textsuperscript{3} King Abdullah University of Science and Technology (KAUST)
}

\date{}

\begin{document}

\maketitle

\begin{abstract}
We propose a distributed regularized Newton method that tracks local Hessians through compressed corrections and achieves a global objective
convergence rate of \ensuremath{O(k^{-2})}.
The method combines error feedback with a scalar-memory
regularization rule: the regularization parameter is the maximum
of a gradient-dependent value and a fixed fraction of its previous
value. This rule maintains a bound on the Hessian
tracking error relative to the regularization shift, even when the
gradient norm drops sharply. For twice continuously differentiable
convex objectives with Lipschitz continuous Hessians and a bounded
initial level set, we establish an explicit finite-iteration objective
bound without assuming strong convexity. The distributed analysis
permits heterogeneous local Hessian Lipschitz constants and compressors
satisfying a pathwise contraction condition. Each iteration
communicates one compressed Hessian correction and an exact gradient
per worker, and performs one shifted linear solve. We consider two
variants: one uses the positive semidefinite projection of the aggregate
Hessian estimate, while the other uses a diagonally shifted estimate and
communicates one additional scalar error norm per worker. When the Hessian at
the minimizer is positive definite, our  approach converges locally
Q-superlinearly. Numerical experiments demonstrate
the practical benefits of our method and compare its performance with
existing methods in the literature.
\end{abstract}

\input{Introduction}

\input{TheoryOneTracker}

\input{TheoryDistributedCase}


\input{NumericalExpProposed}

\input{Conclusions}

\section*{Code availability}
The Python implementations of EF21 and EF21-PF, together with the scripts for reproducing the numerical experiments, are available at \url{https://github.com/imadki/ef21-newton}.

\section*{Acknowledgments}
The authors gratefully acknowledge the support and computing resources provided by the Toubkal Supercomputer~\cite{kissami2025toubkal} (https://toubkal.um6p.ma) at UM6P, Morocco.

\bibliographystyle{plainnat}
\bibliography{reference}
\end{document}

%% file: Introduction.tex
\section{Introduction}
\label{sec:introduction}

Newton's method is famous for its rapid local convergence, but its reliable use requires both globalization and efficient handling of Hessian information.
A full step can be extremely effective once the iterate is close to a minimizer, yet it can be undefined, poorly conditioned, or divergent from a remote initialization.  
These challenges are particularly consequential in distributed optimization.  A gradient can be communicated with $O(d)$ numbers  ($d$ is the dimension of the optimization problem considered), whereas a dense Hessian requires $O(d^2)$ numbers.  Thus, a useful distributed Newton method must address two challenges at once: it must globalize the Newton step, and it must do so with curvature information that is communicated only approximately.

We study the weighted finite-sum problem
\begin{equation}
    \min_{x\in\mathbb{R}^d} f(x)
    \coloneqq \sum_{i=1}^n p_i f_i(x),
    \qquad p_i>0,
    \qquad \sum_{i=1}^n p_i=1,
    \label{eq:problem}
\end{equation}
where worker $i$ has access to a local objective $f_i$.  Our goal, in this paper, is to retain the simple shifted linear system form of regularized Newton methods while replacing the exact Hessian by a compressed, distributed curvature estimate.  The central point of the paper is that this replacement changes the regularization problem: a shift calibrated only to the current gradient can become too small relative to the error in the Hessian approximation.
We address this issue by introducing a memory mechanism that prevents the regularization parameter from decreasing too rapidly relative to the Hessian approximation error.

\subsection{From cubic regularization to gradient regularization}
\label{subsec:intro-regularization}

First-order methods are the de facto methods used in large-scale optimization because their iterations are inexpensive and their communication cost is modest \citep{BottouEtAl2018}.  Their convergence can nevertheless deteriorate substantially in ill-conditioned problems.  Newton's method incorporates curvature and can reduce the number of outer iterations, but the full Newton step need not be globally convergent.  Line-search and trust-region procedures are standard safeguards \citep{ConnEtAl2000}; however, globalizing Newton in this way can require additional model evaluations or subproblems, and particular Newton line-search schemes may fail even in strictly convex minimization \citep{JarreToint2016}.

Cubic regularization \citep{Nesterov2006, BirginMartinez2017, Bergou2017, Bergou2018} is another proposed regularization to make Newton globally convergent.  For convex objectives with Lipschitz continuous Hessians and a bounded initial level set, it attains 
a global $O(k^{-2})$ convergence rate in objective value
\citep{Nesterov2006}.  Its update can be expressed implicitly as
\begin{equation}
    x_{k+1}
    =x_k-
    \left(\nabla^2 f(x_k)+M\|x_{k+1}-x_k\|I\right)^{-1}
    \nabla f(x_k),
    \label{eq:cubic-intro}
\end{equation}
where $M>0$ is a constant, $I$ is the identity matrix, and $\|x_{k+1}-x_k\|$ inside the inversion makes
this update implicit.  This  dependence is the price of the cubic model: computing the step requires solving a nontrivial subproblem.

Quadratic regularization that depends only on $x_k$ offers a computationally attractive alternative
to cubic regularization: it globalizes Newton-type steps through a shifted explicit 
linear system rather than a cubic subproblem. This idea has roots in
Levenberg--Marquardt methods
\citep{Levenberg1944,Marquardt1963,Bergou2020} and has been developed
extensively for Newton methods in convex and unconstrained optimization
\citep{LiEtAl2004,Polyak2009,Ueda2010, Ueda2014}.
A particular  result is due to \citet{Mishchenko2023}, who
showed that the same global $O(k^{-2})$ convergence rate as cubic
regularization can be attained by the gradient-regularized Newton update
\begin{equation}
    x_{k+1}
    =x_k-
    \left(
        \nabla^2 f(x_k)
        +\sqrt{\frac{L}{2}\|\nabla f(x_k)\|}\,I
    \right)^{-1}
    \nabla f(x_k),
    \label{eq:mishchenko-intro}
\end{equation}
where $L$ is a Lipschitz constant of the Hessian. Unlike cubic
regularization, whose shift depends implicitly on the step being
computed, \eqref{eq:mishchenko-intro} determines the shift explicitly
from the current gradient norm. It therefore achieves the same global convergence rate while requiring only a single shifted linear solve per iteration.

The quantity $\sqrt{\|\nabla f(x_k)\|}$ therefore determines the
regularization directly from the current gradient. Related results on
Bregman gradient regularization further demonstrate the scope of this
kind of regularization \citep{DoikovNesterov2023}. 
We extend \eqref{eq:mishchenko-intro} to compressed distributed Hessian estimates.

\subsection{Regularization with compressed Hessian estimates}
\label{subsec:intro-compressed-bridge}
Distributed second-order optimization has motivated Hessian-free and structured curvature models \citep{Martens2010,MartensGrosse2015}, distributed Newton and quasi-Newton methods \citep{DunnerEtAl2018,CraneRoosta2020,SooriEtAl2020}, and compressed Hessian-learning schemes.  Newton-Learn, FedNL, Basis Learn, and Newton-3PC develop increasingly general ways to represent, communicate, and update approximate Hessians \citep{IslamovEtAl2021,SafaryanEtAl2022,QianEtAl2022,IslamovEtAl2023}.  These works establish important local and global guarantees, including cubic and line-search variants.  The present paper isolates a more specific compatibility question: whether the exact-Hessian gradient regularization in \eqref{eq:mishchenko-intro} can remain globally valid when curvature is learned through compressed corrections.

At iteration $k$, let $Z_k$ denote a recursively updated approximation
of the Hessian $\nabla^2 f(x_k)$ maintained at the server, which we
refer to as the Hessian tracker. We consider two variants for
constructing the matrix $B_k$ used in the Newton system. The first
uses the positive semidefinite (PSD) projection of $Z_k$. The second
symmetrizes $Z_k$ and adds a diagonal shift, avoiding the PSD projection. The proposed
updates retain the form of \eqref{eq:mishchenko-intro}, with the exact
Hessian replaced by $B_k$ and the regularization by $\lambda_k>0$:
\begin{equation}
    x_{k+1}
    =x_k-
    \left(B_k+\lambda_k I\right)^{-1}\nabla f(x_k).
    \label{eq:efrn-intro}
\end{equation}
The tracker is updated 
using the EF21 error-feedback mechanism \citep{RichtarikEtAl2021}:
each worker computes the discrepancy between its current local Hessian and its stored local estimate, compresses this discrepancy, and sends the resulting compressed Hessian correction to the server for aggregation.
This operation communicates the information omitted by previous compression calls rather than compressing each fresh Hessian independently. 

This error changes the role of the regularization.  With the exact Hessian, the shift in \eqref{eq:mishchenko-intro} need only control the Taylor remainder of $f$.  With compressed tracking, the regularization must also account for the discrepancy between $B_k$ and the Hessian $\nabla^2f(x_k)$.  A direct substitution of $B_k$ for $\nabla^2f(x_k)$ in \eqref{eq:mishchenko-intro} may therefore lead to insufficient regularization: the gradient norm can fall sharply after one successful step, while a contractive compressor may leave nonnegligible curvature error in the tracker.

{We introduce the following scalar-memory rule to control the
decrease of the regularization parameter:
\begin{equation}
    \lambda_k=at_k,
    \qquad
    t_k=
    \max\left\{
      \sqrt{\|\nabla f(x_k)\|},
      \theta t_{k-1}
    \right\},
    \label{eq:memory-intro}
\end{equation}
where $a>0$ and the memory factor $\theta$ is chosen larger than the
compressor's contraction factor and smaller than one. 
Consequently, the proposed update \eqref{eq:efrn-intro} differs from
the exact-Hessian update \eqref{eq:mishchenko-intro} in two respects:
it uses a compressed-tracker-based matrix $B_k$ in place of
$\nabla^2 f(x_k)$, and it uses $t_k$ in place of the instantaneous
quantity $\sqrt{\|\nabla f(x_k)\|}$. The two variants of our updates differ in how
they construct $B_k$: by PSD projection or by symmetrization and a diagonal shift.}


The update \eqref{eq:memory-intro} ensures
$t_k\ge\sqrt{\|\nabla f(x_k)\|}$ and $t_k\ge\theta t_{k-1}$.
These inequalities yield the Hessian tracking bound used in the
convergence analysis. With exact Hessian updates, setting $\theta=0$
recovers a gradient-regularized Newton update.


Among existing communication-efficient Newton methods, PACGR-Newton
\citep{ZhangEtAl2024} is particularly close to our approach.
It combines gradient-dependent regularization with compressed Hessian
corrections and computes each step through a shifted linear solve.
Its periodic variant updates and communicates Hessian information only
at selected iterations and incorporates an aggregated Hessian-error
term explicitly into the regularization shift. For convex objectives,
its analysis provides a global gradient-norm complexity bound. Table \ref{tab:related-methods} summarizes the most related works and their global guarantees.

\begin{table}[tbp]
  \centering
  \caption{Most related methods and their global guarantees.
 }
  \label{tab:related-methods}
  \small
  \setlength{\tabcolsep}{4pt}
  \renewcommand{\arraystretch}{1.12}
  \begin{tabularx}{\textwidth}{
    @{}p{0.26\textwidth}p{0.16\textwidth}XX@{}
  }
    \toprule
    Method & Curvature & Globalization & Guarantee \\
    \midrule

    Cubic Newton
    \citep{Nesterov2006}
    & Exact
    & Cubic model
    & $O(k^{-2})$ objective gap \\

    Regularized Newton
    \citep{Mishchenko2023,DoikovNesterov2023}
    & Exact
    & Gradient regularization
    & $O(k^{-2})$ objective gap \\

    Cubic-Newton-Learn
    \citep{IslamovEtAl2021}
    & Compressed
    & Cubic model
    & $O(k^{-1})$ objective gap \\

    FedNL-LS
    \citep{SafaryanEtAl2022}
    & Compressed
    & Line search
    & Linear rate under strong convexity \\

    FedNL-CR
    \citep{SafaryanEtAl2022}
    & Compressed
    & Cubic model
    & $O(k^{-1})$ objective gap \\

    PACGR-Newton
    \citep{ZhangEtAl2024}
    & Compressed, periodic
    & Gradient and error-dependent shift
    & Convex gradient-norm complexity \\

    This work
    & Compressed
    & Scalar-memory regularization
    & $O(k^{-2})$ objective gap \\
    \bottomrule
  \end{tabularx}

  \vspace{0.4em}
\end{table}

\subsection{Contributions, organization and notations}
\label{subsec:intro-contributions}

\smartparagraph{Contributions.} The contributions of this paper are summarized as follows:

\myNum{i} \smartparagraph{Compressed regularized Newton close to the exact-Hessian update.}
We derive a distributed error-feedback Newton method whose primal step
is the compressed-curvature analogue of
\eqref{eq:mishchenko-intro}. The scalar-memory rule
\eqref{eq:memory-intro} is the additional state needed to reconcile
gradient-dependent regularization with compressed Hessian correction.
We consider two variants: one uses the PSD projection of the aggregate
tracker, while the other uses a diagonal shift to ensure positive
semidefiniteness without any projection.

\myNum{ii} \smartparagraph{Global $O(k^{-2})$ objective convergence under contractive compression.}
For twice continuously differentiable convex objectives with
Lipschitz continuous Hessians and a bounded initial level set, we
establish explicit finite-iteration objective bounds of order
$O(k^{-2})$ for both variants. The distributed analysis allows
heterogeneous local Hessian-Lipschitz constants and heterogeneous
pathwise-contractive compressors; the local objective functions do not
need to be convex. The analysis establishes a tracking invariant that
relates the Hessian approximation error to $t_k$.
A Lyapunov function combining the objective gap and scalar memory then
yields the global rate. We also
establish local Q-superlinear convergence when the Hessian at the
minimizer is positive definite, and show that, with a fixed positive
memory factor, the memory branch is eventually active at every
iteration.



\myNum{iii} \smartparagraph{Numerical experiments.}
We conduct numerical experiments in both single-tracker and distributed settings to assess the practical behavior of our proposed method. The experiments investigate the role of the  memory scalar, the sensitivity to
algorithmic parameters, and the communication savings enabled by Hessian
compression. We also compare the convergence and computational
performance of our method with existing approaches in the literature.


\smartparagraph{Organization.}
The rest of the paper is organized as follows:
Section \ref{sec:one-tracker} introduces the one-tracker
Hessian-compression variants and establishes their global objective
convergence. It also analyzes parameter selection, initialization,
the uncompressed case, and local convergence.
Section \ref{sec:DistributedCase} extends the methods and their
convergence guarantees to a distributed setting with heterogeneous
local gradients, Hessians and compressors.
Section \ref{sec:experiments} presents the numerical experiments,
examining scalar memory, parameter sensitivity, and communication
efficiency. Section \ref{sec:Conclusion} concludes the paper.


\smartparagraph{Notation.}
The Euclidean inner product and norm are denoted by $\langle\cdot,\cdot\rangle$ and $\|\cdot\|$. For matrices, $\langle U,V\rangle_{\mathrm F}=\operatorname{tr}(U^\top V)$ denotes the Frobenius inner product, while $\|\cdot\|_{\mathrm F}$ and $\|\cdot\|_{\mathrm{op}}$ denote the Frobenius and operator norms. The identity matrix is denoted by $I$. A symmetric matrix $M$ is positive semidefinite (PSD), written $M\succeq0$, if $v^\top Mv\ge0$ for every vector $v$. We write $\Pi_+$ for the Frobenius projection onto the PSD cone.

The initial iterate and a minimizer are denoted by $x_0$ and $x^\star$. We write $H(x)=\nabla^2 f(x)$ and $H_k=H(x_k)$. At iteration $k$, the step and objective gap are $s_k=x_{k+1}-x_k$ and $\Delta_k=f(x_k)-f(x^\star)$. The scalar $t_k$ is defined by \eqref{eq:memory-intro}, and $\lambda_k=at_k$ is the regularization shift.

In the distributed setting, $n$ is the number of workers, $f_i$ is
worker $i$'s local objective, and $p_i$ is its weight in the aggregate
objective. We write $H_i(x)=\nabla^2 f_i(x)$. The matrices $Z_{i,k}$
and $Z_k=\sum_i p_iZ_{i,k}$ denote the local and aggregate Hessian
trackers, respectively. The matrix $B_k$ used in the server's linear
solve is constructed as
\[
    B_k=
    \begin{cases}
        \Pi_+(Z_k),
        & \text{for the projection-based variant},\\[2mm]
        \dfrac{Z_k+Z_k^\top}{2}
        +\delta_k I,
        & \text{for the projection-free variant},
    \end{cases}
\]
where $\delta_k$ is defined in
\eqref{eq:distributed-shift}. The notation $\mathcal C_{i,k}$
denotes worker $i$'s compressor at iteration $k$, with contraction
factor $q_i$; in the one-tracker setting, these are written
$\mathcal C$ and $q$.


%% file: TheoryOneTracker.tex
\section{Convergence theory: one tracker}
\label{sec:one-tracker}

We first analyze the proposed method with a single Hessian tracker.
The worker computes the exact Hessian and communicates compressed
corrections to the server, which performs the regularized Newton step.
The regularization controls both the nonlinear Taylor remainder
and the error in the Hessian estimate through the scalar-memory
rule in Algorithm~\ref{alg:RNA}.

We consider two variants of Algorithm~\ref{alg:RNA}. The first uses
the PSD projection of the Hessian tracker in the linear solve. The
second symmetrizes the tracker and adds a diagonal shift, avoiding
the projection.

We first bound the error in each Hessian estimate. The resulting
descent and gradient estimates lead to a common proof of global
and local convergence for both variants.

\begin{algorithm}[H]
\caption{Regularized Newton with one EF21 Hessian update}
\label{alg:RNA}
\begin{algorithmic}[1]
\Require $x_0$ with $\nabla f(x_0)\ne0$; $L,\sigma,q$ with $\sigma\ge L/2$;
$\theta\in(q,1)$; $m=qL/(\theta-q)$; a choice of variant; and $a>0$
such that
\[
a^2>
\begin{cases}
\sigma/3+m/2, & \text{projection-based variant},\\
\sigma/3, & \text{projection-free variant}.
\end{cases}
\]
\State Set $Z_0=H(x_0)$ and
$t_0=\sqrt{\|\nabla f(x_0)\|}$.
\For{$k=0,1,2,\ldots$}
    \If{using the projection-based variant}
        \State Set $B_k=\Pi_+(Z_k)$.
    \Else
        \State Set $\delta_k=\min\{\|Z_k-H(x_k)\|_F,(m/a)t_k\}$
        and $B_k=(Z_k+Z_k^\top)/2+\delta_kI$.
    \EndIf
    \State Set $\lambda_k=at_k$.
    \State Solve $(B_k+\lambda_k I)s_k=-\nabla f(x_k)$
    and set $x_{k+1}=x_k+s_k$.
    \State Set
    $t_{k+1}=\max\{\sqrt{\|\nabla f(x_{k+1})\|},\theta t_k\}$.
    \State Set
    $Z_{k+1}=Z_k+\mathcal C(H(x_{k+1})-Z_k)$.
\EndFor
\end{algorithmic}
\end{algorithm}

In both variants, the step $s_k$ is computed by solving
\begin{equation}
\label{eq:newton-step}
(B_k+at_kI)s_k=-\nabla f(x_k).
\end{equation}

The initialization and memory update give $t_k\ge\theta^k t_0>0$.
If $\nabla f(x_k)=0$, the positive definiteness established in
Lemma~\ref{lem:memory} and \eqref{eq:newton-step} give $s_k=0$.

The stored matrix $Z_k$ accumulates compressed corrections, and
$B_k$ is used for the linear solve. Each iteration
requires one Hessian evaluation, one compression of a Hessian
discrepancy, and one shifted linear solve. The projection-based
variant also computes $\Pi_+(Z_k)$. For the projection-free
variant, the worker sends the scalar $\|Z_k-H(x_k)\|_F$ with its
gradient and compressed correction.

\subsection{Assumptions and preliminary bounds}

Our first assumption supplies the smoothness needed to
control Hessian variation and the level-set bound used to convert
gradient estimates into objective estimates.

\begin{assumption}[Convexity, smoothness, and a bounded level set]
\label{ass:convsmoothboundedlevelset}
The function $f$ is convex and twice continuously differentiable.
There is a known constant $L>0$ such that
\begin{equation}
\label{eq:Hesslips}
\|H(x)-H(y)\|_F\le L\|x-y\|
\qquad\text{for all }x,y\in\mathbb R^d.
\end{equation}
A minimizer $x^\star$ exists, and there is a constant $D>0$ such
that $\|x-x^\star\|\le D$ whenever $f(x)\le f(x_0)$.
\end{assumption}

The inequality 
\eqref{eq:Hesslips} implies the following Taylor estimates for any
$\sigma\ge L/2$
\begin{align}
\|\nabla f(x+s)-\nabla f(x)-H(x)s\|
&\le \sigma\|s\|^2, \label{eq:taylor-gradient}\\
f(x+s)-f(x)-\langle\nabla f(x),s\rangle
-\frac12s^\top H(x)s
&\le \frac{\sigma}{3}\|s\|^3. \label{eq:taylor-function}
\end{align}
See, for example, Lemma~1 in \cite{Nesterov2006}. The constant $L$
controls the movement of the Hessian target, whereas $\sigma$
controls the Taylor remainders. The method uses these constants but
does not require $D$ or a minimizer.

\begin{assumption}[Pathwise contractive compression]
\label{ass:compression}
For a known $q\in[0,1)$, the compressor satisfies
\begin{equation}
\label{eq:compression}
\|\mathcal C(M)-M\|_F\le q\|M\|_F
\qquad\text{for every }M\in\mathbb R^{d\times d}.
\end{equation}
\end{assumption}

The compressor may vary between iterations, provided the same
pathwise bound holds at every call.  
The case $q=0$ corresponds to exact communication.

The next lemma collects examples of compressors satisfying
Assumption~\ref{ass:compression}. They need not preserve symmetry:
both variants use a symmetric matrix $B_k$ in the linear solve.

\begin{lemma}[Examples of pathwise contractive compressors]
\label{lem:cheap-compressors}
Let $M\in\mathbb R^{d\times d}$ and $N=d^2$. Each of the following
constructions satisfies
$\|\mathcal C(M)-M\|_F\le q\|M\|_F$ for every input matrix, with the
stated contraction factor.

\begin{enumerate}
\item \textbf{Entrywise top-$K$ sparsification.}
For $1\le K\le N$, let $I_K(M)$ contain the indices of the $K$
largest-magnitude entries of $M$, with ties resolved arbitrarily.
Set
\[
[\mathcal C_K(M)]_{ab}=
\begin{cases}
M_{ab}, & (a,b)\in I_K(M),\\
0, & \text{otherwise}.
\end{cases}
\qquad
q=\sqrt{1-\frac{K}{N}}.
\]

\item \textbf{Block top-$K$ sparsification.}
Partition the matrix indices into $B$ disjoint nonempty blocks.
Retain the $K$ blocks with the largest squared Frobenius norms and
set the others to zero. The contraction factor is
$q=\sqrt{1-K/B}$.

\item \textbf{Norm-based thresholding.}
For $q\in(0,1)$, set
$\tau(M)=q\|M\|_F/d$ and
\[
[\mathcal C_{\mathrm{thr}}(M)]_{ab}=
\begin{cases}
M_{ab}, & |M_{ab}|>\tau(M),\\
0, & |M_{ab}|\le\tau(M).
\end{cases}
\]

\item \textbf{Deterministic quantization.}
For $q\in(0,1)$ and $M\ne0$, set
$h(M)=2q\|M\|_F/d$ and
\[
[\mathcal C_{\mathrm{quant}}(M)]_{ab}
=h(M)\operatorname{round}\!\left(\frac{M_{ab}}{h(M)}\right),
\]
where rounding is to a nearest integer. Set
$\mathcal C_{\mathrm{quant}}(0)=0$.
\end{enumerate}
\end{lemma}

\begin{proof}
For entrywise top-$K$, order the squared entries as
$v_1\ge\cdots\ge v_N\ge0$. The largest $K$ entries contain at least
a fraction $K/N$ of the total squared norm. Consequently,
\[
\|\mathcal C_K(M)-M\|_F^2
=\sum_{j=K+1}^N v_j
\le\left(1-\frac KN\right)\|M\|_F^2.
\]
The same argument applied to the squared Frobenius norms of the blocks proves the
block-sparsification bound.

For thresholding, every discarded entry has magnitude at most
$\tau(M)$, so
\[
\|\mathcal C_{\mathrm{thr}}(M)-M\|_F^2
\le d^2\tau(M)^2=q^2\|M\|_F^2.
\]
For quantization, nearest-integer rounding introduces an error of
at most $h(M)/2$ in each entry. Thus, for $M\ne0$,
\[
\|\mathcal C_{\mathrm{quant}}(M)-M\|_F^2
\le \frac{d^2h(M)^2}{4}=q^2\|M\|_F^2.
\]
The bound also holds at $M=0$. Taking square roots completes the
proof.
\end{proof}

For nonlinear least squares, the Gauss--Newton matrix also admits a
useful \emph{pointwise} relative Hessian-error bound under additional
assumptions. This observation concerns approximation of the Hessian
itself; it does not, by itself, define a compressor satisfying
\eqref{eq:compression} on arbitrary tracker discrepancies.

\begin{lemma}[Gauss--Newton approximation]
\label{lem:gauss-newton-contraction}
Let $F:\mathbb R^d\to\mathbb R^n$ be twice continuously
differentiable with convex components, and let
$f(x)=\tfrac12\|F(x)\|_2^2$. At a given point $x$, suppose that, for
constants $\sigma_{\mathrm{GN}},\theta_{\mathrm{GN}}>0$,
\[
F_i(x)\ge0\quad(i=1,\ldots,n),\qquad 
J(x)^\top J(x)\succeq\sigma_{\mathrm{GN}}^2 I, \text{ and }
\]
\[
\|F(x)\|_2
\left(\sum_{i=1}^n\|\nabla^2F_i(x)\|_F^2\right)^{1/2}
\le\theta_{\mathrm{GN}}\sigma_{\mathrm{GN}}^2,
\]
where $J(x)$ is the Jacobian of $F$. Then
$A(x)=J(x)^\top J(x)$ satisfies
\[
\|A(x)-\nabla^2f(x)\|_F
\le q_{\mathrm{GN}}\|\nabla^2f(x)\|_F,
\qquad
q_{\mathrm{GN}}
=\frac{\theta_{\mathrm{GN}}}
{\sqrt{\theta_{\mathrm{GN}}^2+d}}<1.
\]
\end{lemma}

\begin{proof}
Suppress the dependence on $x$ and write
\[
H=A+S,\qquad
A=J^\top J,\qquad
S=\sum_{i=1}^n F_i\nabla^2F_i.
\]
By Cauchy--Schwarz,
\[
\|S\|_F^2
\le \|F\|_2^2\sum_{i=1}^n\|\nabla^2F_i\|_F^2
\le \theta_{\mathrm{GN}}^2\sigma_{\mathrm{GN}}^4.
\]
Convexity of the components and nonnegative residuals imply
$S\succeq0$. Moreover, $A\succeq\sigma_{\mathrm{GN}}^2I$, so
$\|A\|_F^2\ge d\sigma_{\mathrm{GN}}^4$ and
$\operatorname{tr}(AS)\ge0$. It follows that
\[
\|H\|_F^2
\ge d\sigma_{\mathrm{GN}}^4+\|S\|_F^2
\ge\left(1+\frac{d}{\theta_{\mathrm{GN}}^2}\right)\|S\|_F^2.
\]
Since $H-A=S$, taking square roots proves the claim.
\end{proof}

\subsection{Hessian estimates and tracking accuracy}

Compression may produce a nonsymmetric or indefinite tracker. We
consider two ways to construct a symmetric PSD matrix for the Newton
system. The projection-based variant projects the tracker onto the
PSD cone, while the projection-free variant symmetrizes the tracker
and adds the diagonal shift $\delta_kI$ in Algorithm~\ref{alg:RNA}.

\begin{definition}[PSD projection]
For $Z\in\mathbb R^{d\times d}$, define
\[
\Pi_+(Z):=\operatorname*{arg\,min}_{Y\in\mathbb S_+^d}
\|Z-Y\|_F^2,
\qquad
\mathbb S_+^d
:=\{Y\in\mathbb R^{d\times d}:Y=Y^\top,\ Y\succeq0\}.
\]
The projection is uniquely defined because the PSD cone is
nonempty, closed, and convex.
\end{definition}

\begin{lemma}[Projection error]\label{lem:projection}
Let $Z\in\mathbb R^{d\times d}$ and $H\in\mathbb S_+^d$.
If
\[
(Z+Z^\top)/2=U\operatorname{diag}(\mu_1,\ldots,\mu_d)U^\top
\]
is an eigendecomposition with orthogonal $U$,
then
\[
\Pi_+(Z)
=U\operatorname{diag}
\bigl(\max\{\mu_1,0\},\ldots,\max\{\mu_d,0\}\bigr)U^\top.
\]
Moreover,
\begin{equation}
\label{eq:projection}
\|\Pi_+(Z)-H\|_F
\le \|Z-H\|_F.
\end{equation}
\end{lemma}

\begin{proof}
The projection optimality condition gives
$\langle Z-\Pi_+(Z),H-\Pi_+(Z)\rangle_F\le0$. Hence
\[
\begin{aligned}
\|Z-H\|_F^2
&=\|Z-\Pi_+(Z)\|_F^2+\|\Pi_+(Z)-H\|_F^2\\
&\quad+2\langle Z-\Pi_+(Z),\Pi_+(Z)-H\rangle_F\\
&\ge\|\Pi_+(Z)-H\|_F^2,
\end{aligned}
\]
which proves \eqref{eq:projection}. For symmetric $Y$,
orthogonality gives
\[
\|Z-Y\|_F^2
=\left\|\frac{Z+Z^\top}{2}-Y\right\|_F^2
+\left\|\frac{Z-Z^\top}{2}\right\|_F^2.
\]
Minimizing the first term in the eigenbasis of $(Z+Z^\top)/2$
gives the stated formula.
\end{proof}

\begin{lemma}[Accuracy of the shifted Hessian estimate]
\label{lem:shift}
If $H_k\succeq0$ and
$\|Z_k-H_k\|_F\le\delta_k\le(m/a)t_k$, then the matrix
$B_k=(Z_k+Z_k^\top)/2+\delta_kI$ satisfies
\begin{equation}
\label{eq:shift-error}
0\preceq B_k-H_k\preceq\frac{2m}{a}t_kI,\qquad B_k\succeq H_k\succeq0.
\end{equation}
\end{lemma}

\begin{proof}
Since $H_k$ is symmetric, the triangle inequality gives
\begin{equation}
\label{eq:sym-error}
\begin{aligned}
\left\|\frac{Z_k+Z_k^\top}{2}-H_k\right\|_{\mathrm{op}}
&\le \left\|\frac{(Z_k-H_k)+(Z_k-H_k)^\top}{2}\right\|_F\\
&\le \|Z_k-H_k\|_F\le\delta_k.
\end{aligned}
\end{equation}
The matrix inside the norm is symmetric. Hence
\[
-\delta_k I
\preceq\frac{Z_k+Z_k^\top}{2}-H_k
\preceq\delta_k I.
\]
Adding $\delta_kI$ and using $\delta_k\le(m/a)t_k$
proves \eqref{eq:shift-error}.
\end{proof}

\subsection{Scalar memory and the tracking invariant}

For $q<\theta<1$, the algorithm uses
\begin{equation}
\label{eq:tk}
m\eqdef\frac{qL}{\theta-q},
\qquad
t_{k+1}\eqdef\max\{\sqrt{\|\nabla f(x_{k+1})\|},\theta t_k\}.
\end{equation}
The identity $q(L+m)=m\theta$ yields the tracking bound below.

\begin{lemma}[Scalar-memory invariant]
\label{lem:memory}
Under Assumptions~\ref{ass:convsmoothboundedlevelset}
and~\ref{ass:compression}, suppose that $\nabla f(x_0)\ne0$.
Then either variant of Algorithm~\ref{alg:RNA} is well defined and
satisfies
\begin{equation}
\label{eq:invariant}
\|\nabla f(x_k)\|\le t_k^2,\qquad
\|Z_k-H_k\|_F\le\frac{m}{a}t_k,\qquad
\|s_k\|\le\frac{t_k}{a}
\end{equation}
for all $k\ge0$.
\end{lemma}

\begin{proof}
By the initialization of $t_0$ and \eqref{eq:tk}, we have
$\|\nabla f(x_k)\|\le t_k^2$ and $t_k\ge\theta^k t_0>0$ at every
generated iterate.

We prove the tracking bound and well-definedness by induction.
Initially, $Z_0=H_0$. Suppose that $x_k$, $Z_k$, and $t_k$ are well
defined and that $\|Z_k-H_k\|_F\le(m/a)t_k$.
For the projection-based variant, $B_k\succeq0$ by definition.
For the projection-free variant, the induction hypothesis gives
$\delta_k=\|Z_k-H_k\|_F$. Convexity of $f$ and
Lemma~\ref{lem:shift} therefore give $B_k\succeq H_k\succeq0$.
Thus, in either case, $B_k+at_kI$ is positive definite, and
\begin{equation}
\label{eq:step-bound}
\|s_k\|\overset{\eqref{eq:newton-step}}{\le}
\frac{\|\nabla f(x_k)\|}{at_k}
\overset{\eqref{eq:tk}}{\le}\frac{t_k}{a}.
\end{equation}
The next iterate and the updates of $Z_{k+1}$ and $t_{k+1}$ are
therefore well defined. Using the induction hypothesis, we obtain
\begin{equation}
\label{eq:tracking-recursion}
\begin{aligned}
\|Z_{k+1}-H_{k+1}\|_F
&=\|\mathcal C(H_{k+1}-Z_k)-(H_{k+1}-Z_k)\|_F\\
&\overset{\eqref{eq:compression}}{\le}q\|H_{k+1}-Z_k\|_F\\
&\overset{\eqref{eq:Hesslips}}{\le}
q\bigl(L\|s_k\|+\|Z_k-H_k\|_F\bigr)\\
&\overset{\eqref{eq:step-bound}}{\le}\frac{q(L+m)}{a}t_k
\overset{\eqref{eq:tk}}{=}\frac{m\theta}{a}t_k
\overset{\eqref{eq:tk}}{\le}\frac{m}{a}t_{k+1}.
\end{aligned}
\end{equation}
This completes the induction.
\end{proof}

For the projection-based variant,
\begin{equation}
\label{eq:projection-tracking}
\|B_k-H_k\|_{\mathrm{op}}\le\|B_k-H_k\|_F
\overset{\eqref{eq:projection}}{\le}\|Z_k-H_k\|_F
\overset{\eqref{eq:invariant}}{\le}\frac{m}{a}t_k.
\end{equation}
For the projection-free variant, Lemmas~\ref{lem:shift}
and~\ref{lem:memory} give
$0\preceq B_k-H_k\preceq(2m/a)t_kI$ by \eqref{eq:shift-error}.

\subsection{From tracking accuracy to objective progress}

The shift must compensate for the Taylor remainder and the effect
of the tracking error. Recall that $a$ is the regularization coefficient
in \eqref{eq:newton-step} and $m$ is given by \eqref{eq:tk}.

\begin{lemma}[Tracking and progress]
\label{lem:progress}
Under the assumptions of Lemma~\ref{lem:memory}, either variant of
Algorithm~\ref{alg:RNA} satisfies the following inequalities:
\begin{align}
\label{eq:descent-certificate}
\Delta_k-\Delta_{k+1}
&\ge
\begin{cases}
\left(a-\dfrac{\sigma/3+m/2}{a}\right)t_k\|s_k\|^2,
&\text{projection-based},\\[1mm]
\left(a-\dfrac{\sigma}{3a}\right)t_k\|s_k\|^2,
&\text{projection-free},
\end{cases}\\[1mm]
\label{eq:gradient-bound}
\|\nabla f(x_{k+1})\|
&\le
\begin{cases}
\left(a+\dfrac{\sigma+m}{a}\right)t_k\|s_k\|,
&\text{projection-based},\\[1mm]
\left(a+\dfrac{\sigma+2m}{a}\right)t_k\|s_k\|,
&\text{projection-free},
\end{cases}\\
\label{eq:gap-gradient}
\Delta_k&\le D\|\nabla f(x_k)\|,
\end{align}
\end{lemma}

\begin{proof}
The objective decrease satisfies
\begin{equation}
\label{eq:descent-proof}
\begin{aligned}
\Delta_k-\Delta_{k+1}
&\overset{\eqref{eq:newton-step},\eqref{eq:taylor-function}}{\ge}
\frac12s_k^\top B_ks_k+at_k\|s_k\|^2\\
&\quad+\frac12s_k^\top(B_k-H_k)s_k-\frac{\sigma}{3}\|s_k\|^3.
\end{aligned}
\end{equation}
Both variants satisfy $B_k\succeq0$. For the projection-based
variant, \eqref{eq:projection-tracking} gives
$s_k^\top(B_k-H_k)s_k\ge-(m/a)t_k\|s_k\|^2$.
For the projection-free variant, this quadratic form is nonnegative
by Lemma~\ref{lem:shift}. Substituting these bounds and
$\|s_k\|\le t_k/a$ from \eqref{eq:step-bound} proves
\eqref{eq:descent-certificate}. The conditions on $a$ make its
coefficients positive, so all iterates remain in the initial sublevel set.

Equation~\eqref{eq:newton-step} also gives
\begin{equation}
\label{eq:gradient-identity}
\begin{aligned}
\nabla f(x_{k+1})={}&\nabla f(x_{k+1})-\nabla f(x_k)-H_ks_k\\
&+(H_k-B_k)s_k-at_ks_k.
\end{aligned}
\end{equation}
Hence
\[
\|\nabla f(x_{k+1})\|
\overset{\eqref{eq:gradient-identity},\eqref{eq:taylor-gradient}}{\le}
\bigl(\sigma\|s_k\|+\|B_k-H_k\|_{\mathrm{op}}+at_k\bigr)\|s_k\|.
\]
The operator norm is bounded by $(m/a)t_k$ for the projection-based
variant by \eqref{eq:projection-tracking}, and by $(2m/a)t_k$ for
the projection-free variant by Lemma~\ref{lem:shift}.
Together with \eqref{eq:step-bound}, these bounds prove
\eqref{eq:gradient-bound}. Finally, convexity and Cauchy--Schwarz give
\begin{equation}
\label{eq:gap-gradient-derived}
\begin{aligned}
\Delta_k&\le\langle\nabla f(x_k),x_k-x^\star\rangle
\le\|\nabla f(x_k)\|\|x_k-x^\star\|\\
&\overset{\text{Assumption}~\ref{ass:convsmoothboundedlevelset}}{\le}
D\|\nabla f(x_k)\|.
\end{aligned}
\end{equation}
\end{proof}

\begin{lemma}[Combined progress]
\label{lem:combined}
Under the assumptions of Lemma~\ref{lem:memory}, define
\begin{equation}
\label{eq:combined-constant}
A\eqdef
\begin{cases}
\dfrac{a(a^2-\sigma/3-m/2)}{(a^2+\sigma+m)^2},
&\text{projection-based},\\[2mm]
\dfrac{a(a^2-\sigma/3)}{(a^2+\sigma+2m)^2},
&\text{projection-free}.
\end{cases}
\end{equation}
Then $A>0$, and either variant of Algorithm~\ref{alg:RNA} satisfies
\begin{equation}
\label{eq:combined}
\Delta_k-\Delta_{k+1}\ge A\frac{\|\nabla f(x_{k+1})\|^2}{t_k}
\end{equation}
for all $k\ge0$.
\end{lemma}

\begin{proof}
Eliminating $\|s_k\|$ between \eqref{eq:descent-certificate} and
\eqref{eq:gradient-bound} gives \eqref{eq:combined} with the
corresponding value of $A$ in \eqref{eq:combined-constant}.
The conditions on $a$ in Algorithm~\ref{alg:RNA} ensure $A>0$.
\end{proof}

\subsection{Global objective convergence}

We combine the objective gap and $t_k^3$ to account for both cases
in the memory update~\eqref{eq:tk}.

\begin{theorem}[Global objective rate]
\label{thm:rate}
Under Assumptions~\ref{ass:convsmoothboundedlevelset}
and~\ref{ass:compression}, choose
$0<w<\chi\eqdef(256/27)^{1/3}$ and define
\begin{equation}
 \begin{gathered}
 \eta\eqdef wA,\qquad
 \zeta\eqdef\min\left\{w(1-\theta^3),\ w-\frac{27w^4}{256}\right\},
 \qquad\Gamma\eqdef A\zeta>0,\\
 \Phi_k\eqdef\Delta_k+\eta t_k^3,\qquad
 Q\eqdef D+\eta^{2/3}\Phi_0^{1/3}.
 \end{gathered}
 \label{eq:potential}
\end{equation}
If $\nabla f(x_0)\ne0$, Algorithm~\ref{alg:RNA} satisfies
\begin{equation}
 \Delta_k\le
 \left(\Phi_0^{-1/2}+\frac{\Gamma}{2Q^{3/2}}k\right)^{-2},
 \qquad
 \limsup_{k\to\infty}k^2\Delta_k\le\frac{4D^3}{\Gamma^2}.
 \label{eq:rate}
\end{equation}
\end{theorem}
\begin{proof}
By Lemma~\ref{lem:memory}, $t_k>0$, and
\begin{equation}
\label{eq:potential-difference}
\Phi_k-\Phi_{k+1}
\overset{\eqref{eq:potential}}{=}
\Delta_k-\Delta_{k+1}+\eta(t_k^3-t_{k+1}^3).
\end{equation}
If $t_{k+1}=\theta t_k$, then
\begin{equation}
\label{eq:memory-case}
\Phi_k-\Phi_{k+1}
\overset{\eqref{eq:potential-difference},\eqref{eq:descent-certificate}}{\ge}
Aw(1-\theta^3)t_k^3.
\end{equation}
Otherwise, \eqref{eq:tk} gives
$\|\nabla f(x_{k+1})\|=t_{k+1}^2$. Young's inequality with
exponents $4/3$ and $4$ yields
\begin{equation}
\label{eq:quartic-minimum}
w t_{k+1}^3\le\frac{t_{k+1}^4}{t_k}
+\frac{27w^4}{256}t_k^3.
\end{equation}
Consequently,
\begin{equation}
\label{eq:potential-drop}
\begin{aligned}
\Phi_k-\Phi_{k+1}
&\overset{\eqref{eq:combined},\eqref{eq:potential-difference}}{\ge}
A\left[\frac{t_{k+1}^4}{t_k}+w(t_k^3-t_{k+1}^3)\right]\\
&\overset{\eqref{eq:quartic-minimum}}{\ge}
A\left(w-\frac{27w^4}{256}\right)t_k^3.
\end{aligned}
\end{equation}
Thus both cases imply
\begin{equation}
\label{eq:dissipation}
\Phi_k-\Phi_{k+1}
\overset{\eqref{eq:memory-case},\eqref{eq:potential-drop}}{\ge}
\Gamma t_k^3.
\end{equation}
Here $\Gamma>0$ because $0<w<\chi$ and $\theta<1$.

It follows that $\eta t_k^3\le\Phi_k\le\Phi_0$. Thus
\begin{equation}
\label{eq:potential-size}
\begin{aligned}
\Phi_k
&\overset{\eqref{eq:gap-gradient}}{\le}
D\|\nabla f(x_k)\|+\eta t_k^3
\overset{\eqref{eq:invariant}}{\le}(D+\eta t_k)t_k^2\\
&\overset{\eqref{eq:potential},\eqref{eq:dissipation}}{\le}
\bigl(D+\eta^{2/3}\Phi_0^{1/3}\bigr)t_k^2
\overset{\eqref{eq:potential}}{=}Qt_k^2.
\end{aligned}
\end{equation}
Therefore,
\begin{equation}
\label{eq:scalar-recurrence}
\Phi_k-\Phi_{k+1}
\overset{\eqref{eq:dissipation}}{\ge}\Gamma t_k^3
\overset{\eqref{eq:potential-size}}{\ge}
\frac{\Gamma}{Q^{3/2}}\Phi_k^{3/2}.
\end{equation}
Since $\Phi_k\ge\eta t_k^3>0$, convexity of $v\mapsto v^{-1/2}$ gives
\begin{equation}
\label{eq:unroll}
\Phi_{k+1}^{-1/2}-\Phi_k^{-1/2}
\ge\frac{\Phi_k-\Phi_{k+1}}{2\Phi_k^{3/2}}
\overset{\eqref{eq:scalar-recurrence}}{\ge}\frac{\Gamma}{2Q^{3/2}}.
\end{equation}
Summing this inequality proves
\begin{equation}
\label{eq:potential-rate}
\Delta_k\overset{\eqref{eq:potential}}{\le}\Phi_k
\overset{\eqref{eq:unroll}}{\le}
\left(\Phi_0^{-1/2}+\frac{\Gamma k}{2Q^{3/2}}\right)^{-2}.
\end{equation}

In particular, $\Phi_k\to0$ and $t_k\to0$.
For any $\epsilon>0$, choose $K$ such that $\eta t_k\le\epsilon$
for all $k\ge K$. Then \eqref{eq:potential-size} gives
$\Phi_k\le(D+\epsilon)t_k^2$. Repeating the argument
in \eqref{eq:scalar-recurrence}--\eqref{eq:unroll} from $K$ gives
\begin{equation}
\label{eq:tail-rate}
\Delta_k\le
\left(\Phi_K^{-1/2}
+\frac{\Gamma(k-K)}{2(D+\epsilon)^{3/2}}\right)^{-2}
\qquad(k\ge K).
\end{equation}
Therefore $\limsup_{k\to\infty}k^2\Delta_k\le4(D+\epsilon)^3/\Gamma^2$.
Letting $\epsilon\downarrow0$ proves the second bound in \eqref{eq:rate}.
\end{proof}

\subsection{Optimizing the guarantee and interpreting its cost}
\label{sec:optimconstants}

The memory factor $\theta$ controls the decrease of $t_k$ and
enters the tracking bound through $m=qL/(\theta-q)$.
We now choose $a$ and $\theta$ to maximize the constant $\Gamma$
in Theorem~\ref{thm:rate}. For the parameter-selection calculations,
write
\begin{equation}
\label{eq:constants}
(S,T)\eqdef
\begin{cases}
(\sigma/3+m/2,\,\sigma+m),&\text{projection-based},\\
(\sigma/3,\,\sigma+2m),&\text{projection-free}.
\end{cases}
\end{equation}
Then $A=a(a^2-S)/(a^2+T)^2$ by \eqref{eq:combined-constant}, and
the corresponding restriction on $a$ is $a^2>S$.

\begin{proposition}[Optimal scalar choices for a fixed memory factor]
\label{prop:optimalconsts}
Fix $\sigma>0$, $\theta\in(q,1)$ and hence $m,S,T$. Among all $a>0$ with $a^2>S$ and
$0<w<\chi$, the largest $\Gamma$ is attained at
\begin{equation}
\label{eq:aw}
a^2=
\frac{3(S+T)+\sqrt{9(S+T)^2-4ST}}{2},
\qquad
w=\max\left\{\frac43,\chi\theta\right\}.
\end{equation}
For this choice of $w$,
\begin{equation}
\label{eq:xi}
\zeta=
\begin{cases}
1, & \theta\le4^{-1/3},\\
\chi\theta(1-\theta^3), & \theta>4^{-1/3}.
\end{cases}
\end{equation}
\end{proposition}

\begin{proof}
For fixed $\theta$, the factor $A$ in $\Gamma=A\zeta$ depends only
on $a$, while $\zeta$ depends only on $w$. We therefore maximize
them separately.

Using \eqref{eq:combined-constant} and \eqref{eq:constants},
\begin{equation}
\label{eq:A}
A=\frac{a(a^2-S)}{(a^2+T)^2}.
\end{equation}
Logarithmic differentiation gives
\[
\frac{d}{da}\log A
=\frac{-a^4+3(S+T)a^2-ST}{a(a^2-S)(a^2+T)}.
\]
The denominator is positive. The quadratic in $a^2$ with opposite
sign in the numerator is negative at $a^2=S$ and tends to infinity
as $a^2\to\infty$. Its larger root gives the unique maximizer on
$a^2>S$, as stated in \eqref{eq:aw}.

The two terms defining $\zeta$ in \eqref{eq:potential} are equal at
$w=\chi\theta$. The term $w(1-\theta^3)$ is increasing in $w$,
whereas $w-27w^4/256$ increases up to $w=4/3$, where it equals $1$,
and decreases thereafter. Their minimum is therefore maximized at
$w=\max\{4/3,\chi\theta\}$, which gives \eqref{eq:xi}.
\end{proof}

\paragraph{Choice of the memory factor.}
For $q>0$, one may optimize the resulting one-dimensional
function $\Gamma(\theta)$ over $q<\theta<1$. An interior maximizer
exists: as $\theta\downarrow q$, $m$ tends to
infinity and the optimized $A$ tends to zero; as
$\theta\uparrow1$, the factor $\zeta$ tends to zero. 

A simple explicit alternative is
\[
\theta=\frac{1+2q}{3},
\qquad
m=\frac{3qL}{1-q},
\]
followed by \eqref{eq:aw}. For fixed positive $L$ and $\sigma$,
as $q\uparrow1$ this choice gives
\begin{equation}
\label{eq:aa}
a^2=\Theta\!\left(\frac{L}{1-q}\right),\qquad
\Gamma=\Theta\!\left(
\frac{(1-q)^{3/2}}{\sqrt L}\right),\qquad
\frac{4D^3}{\Gamma^2}
=O\!\left(\frac{LD^3}{(1-q)^3}\right).
\end{equation}

Indeed, $m=3qL/(1-q)$. For the projection-based variant,
$S/m\to1/2$ and $T/m\to1$, while for the projection-free variant,
$S/m\to0$ and $T/m\to2$. Equation~\eqref{eq:aw} therefore gives
\[
\frac{a^2}{m}\longrightarrow
\begin{cases}
(9+\sqrt{73})/4,&\text{projection-based},\\
6,&\text{projection-free}.
\end{cases}
\]
Equation~\eqref{eq:A} then gives the positive limits
\[
A\sqrt m\longrightarrow
\begin{cases}
\dfrac{2(7+\sqrt{73})\sqrt{9+\sqrt{73}}}{(13+\sqrt{73})^2},
&\text{projection-based},\\[2mm]
\dfrac{3\sqrt6}{32},&\text{projection-free}.
\end{cases}
\]
Moreover, \eqref{eq:xi} gives
\[
\frac{\zeta}{1-q}
=\chi\theta(1+\theta+\theta^2)\frac{1-\theta}{1-q}
\longrightarrow2\chi,
\]
which proves \eqref{eq:aa}.

More generally, let $\theta=q+\beta(1-q)$ with $0<\beta<1$.
For $q$ sufficiently close to $1$, $m=qL/[\beta(1-q)]$ and
\eqref{eq:xi} give
\[
\Gamma
=\frac{A\sqrt m}{\sqrt{qL}}\,
\chi\theta(1+\theta+\theta^2)
(1-\beta)\sqrt\beta\,(1-q)^{3/2}.
\]
The limit of $A\sqrt m$ depends only on the variant, and
$\theta(1+\theta+\theta^2)\to3$.
These limits are uniform in $0<\beta<1$, since
$m\ge qL/(1-q)\to\infty$ and $q<\theta<1$.
The factor $(1-\beta)\sqrt\beta$ is maximized at $\beta=1/3$.
Thus $\theta=(1+2q)/3$ asymptotically maximizes $\Gamma$ as $q\uparrow1$.

\subsection{Initialization and the uncompressed case}

For $q>0$, any initial tracker is allowed if
\[
t_0\ge\max\left\{\sqrt{\|\nabla f(x_0)\|},
\frac{a}{m}\|Z_0-H_0\|_F\right\}.
\]
This initialization supplies the two initial bounds in
Lemma~\ref{lem:memory}, so the same induction and convergence bounds
apply. Algorithm~\ref{alg:RNA} uses $Z_0=H_0$.

When $q=0$, \eqref{eq:compression} and exact initialization give
$Z_k=H_k$ and $B_k=H_k$ for both variants. Set $m=0$ and $\theta=0$
directly. Then $t_k=\sqrt{\|\nabla f(x_k)\|}$, and
\eqref{eq:newton-step} is a square-root regularized Newton update.
At a zero gradient, set $s_k=0$. Theorem~\ref{thm:rate} applies with
$m=\theta=0$ until a minimizer is reached, after which the objective
gap remains zero. The optimized values are $w=4/3$ and $\zeta=1$.

\subsection{Local superlinear convergence and eventual activation of memory}
\label{sec:local-convergence}

The global analysis also yields local convergence properties when
the Hessian at the minimizer is positive definite.

\begin{theorem}[Local superlinear convergence]
\label{thm:local}
Under the assumptions of Theorem~\ref{thm:rate}, suppose that
$\nabla f(x_0)\ne0$, $H(x^\star)\succ0$, and $0<\theta<1$ is fixed.
Then either variant of Algorithm~\ref{alg:RNA} generates iterates
converging to $x^\star$. Unless $x_k=x^\star$ for some finite $k$,
\begin{equation}
\label{eq:local-superlinear}
\lim_{k\to\infty}\frac{\|\nabla f(x_{k+1})\|}{\|\nabla f(x_k)\|}=0,
\qquad
\lim_{k\to\infty}\frac{\|x_{k+1}-x^\star\|}{\|x_k-x^\star\|}=0.
\end{equation}
Moreover, there exist $\mu>0$ and an integer $K$ such that
for every $k\ge K$,
\begin{equation}
\label{eq:memory-active}
t_{k+1}=\theta t_k>\sqrt{\|\nabla f(x_{k+1})\|}.
\end{equation}
For every integer $j\ge0$, $t_{K+j}=\theta^j t_K$ and
\begin{equation}
\label{eq:local-explicit}
\|\nabla f(x_{K+j})\|\le\|\nabla f(x_K)\|
\left[\frac{t_K}{\mu}\left(a+\frac{\sigma+2m}{a}\right)\right]^j
\theta^{j(j-1)/2}.
\end{equation}
\end{theorem}

\begin{proof}
By \eqref{eq:potential-rate}, $\Phi_k\to0$, hence both
$\Delta_k\to0$ and $t_k\to0$. Since $H(x^\star)\succ0$ and the
Hessian is continuous, $f$ is strongly convex in a neighborhood of
$x^\star$. Convexity implies that the segment joining any two
minimizers consists of minimizers. Local strong convexity at
$x^\star$ therefore implies that $x^\star$ is unique. All iterates
belong to the bounded initial sublevel set by
Lemma~\ref{lem:progress}, and every accumulation point is a minimizer
by continuity and $\Delta_k\to0$. Thus $x_k\to x^\star$.

By continuity, there is a constant $\mu>0$ such that $H_k\succeq2\mu I$
for all sufficiently large $k$. For the projection-based variant,
\eqref{eq:projection-tracking} and $t_k\to0$ give $B_k\succeq\mu I$
for all sufficiently large $k$. For the projection-free variant,
\eqref{eq:shift-error} gives $B_k\succeq H_k\succeq\mu I$.
Consequently,
\begin{equation}
\label{eq:local-step-bound}
\|s_k\|\overset{\eqref{eq:newton-step}}{\le}
\frac{1}{\mu}\|\nabla f(x_k)\|.
\end{equation}
Using the larger of the two coefficients in \eqref{eq:gradient-bound},
we obtain
\begin{equation}
\label{eq:local-gradient}
\|\nabla f(x_{k+1})\|
\overset{\eqref{eq:gradient-bound},\eqref{eq:local-step-bound}}{\le}
\frac{1}{\mu}\left(a+\frac{\sigma+2m}{a}\right)t_k
\|\nabla f(x_k)\|.
\end{equation}
If $x_k\ne x^\star$ for every $k$, then $\nabla f(x_k)\ne0$ by
convexity and uniqueness. Since $t_k\to0$, the first limit in
\eqref{eq:local-superlinear} follows. In a sufficiently small ball
around $x^\star$, the Hessian is bounded below by $\mu I$ (reducing
$\mu$ if necessary) and above by $MI$ for some $M\ge\mu$. Applying
these bounds along the segment from $x^\star$ to $x_k$ gives
\begin{equation}
\label{eq:local-gradient-distance}
\mu\|x_k-x^\star\|\le\|\nabla f(x_k)\|\le M\|x_k-x^\star\|.
\end{equation}
Thus
\[
\frac{\|x_{k+1}-x^\star\|}{\|x_k-x^\star\|}
\overset{\eqref{eq:local-gradient-distance}}{\le}
\frac{M}{\mu}\frac{\|\nabla f(x_{k+1})\|}{\|\nabla f(x_k)\|}
\longrightarrow0.
\]
Moreover,
\[
\frac{\sqrt{\|\nabla f(x_{k+1})\|}}{\theta t_k}
\overset{\eqref{eq:local-gradient},\eqref{eq:invariant}}{\le}
\frac{1}{\theta}\sqrt{\frac{1}{\mu}
\left(a+\frac{\sigma+2m}{a}\right)}\sqrt{t_k}\longrightarrow0.
\]
The update \eqref{eq:tk} therefore gives \eqref{eq:memory-active}.
In particular, $t_{K+j}=\theta^j t_K$ for every integer $j\ge0$.
Therefore,
\[
\begin{aligned}
\|\nabla f(x_{K+j})\|
&\overset{\eqref{eq:local-gradient}}{\le}\|\nabla f(x_K)\|
\prod_{\ell=0}^{j-1}\frac{1}{\mu}
\left(a+\frac{\sigma+2m}{a}\right)t_{K+\ell}\\
&\overset{\eqref{eq:memory-active}}{=}\|\nabla f(x_K)\|
\left[\frac{t_K}{\mu}\left(a+\frac{\sigma+2m}{a}\right)\right]^j
\theta^{j(j-1)/2},
\end{aligned}
\]
which proves \eqref{eq:local-explicit}.
\end{proof}

%% file: TheoryDistributedCase.tex
\section{Convergence theory: distributed and heterogeneous setting}
\label{sec:DistributedCase}

We now extend the one-tracker analysis to the distributed problem
\[
f(x)=\sum_{i=1}^n p_i f_i(x),
\qquad
p_i>0,
\qquad
\sum_{i=1}^n p_i=1.
\]
Each worker maintains a local Hessian tracker and communicates a
compressed correction to the server. The server aggregates these
corrections and computes a regularized Newton step using the
same two constructions of $B_k$ as in Algorithm~\ref{alg:RNA}.

We bound the tracking error at each worker and combine the resulting
bounds. This permits heterogeneous Hessians and compressors;
convexity is required only for the aggregate objective.

\subsection{Assumptions and distributed parameters}

The following assumption adapts
Assumptions~\ref{ass:convsmoothboundedlevelset}
and~\ref{ass:compression} to the distributed setting.

\begin{assumption}[Distributed objective and local compression]
\label{ass:local-assumptions}
The aggregate objective $f$ is convex, has a minimizer $x^\star$,
and has a bounded initial sublevel set: there is a constant $D>0$
such that $\|x-x^\star\|\le D$ whenever $f(x)\le f(x_0)$.

Each local function $f_i$ is twice continuously differentiable.
For known constants $L_i\ge0$ and $q_i\in[0,1)$, its Hessian and
compressor satisfy, for all $x,y\in\mathbb R^d$, every
$M\in\mathbb R^{d\times d}$, and every iteration $k$,
\begin{equation}
\label{eq:local-assumptions}
\|H_i(x)-H_i(y)\|_F\le L_i\|x-y\|,
\qquad
\|\mathcal C_{i,k}(M)-M\|_F\le q_i\|M\|_F,
\qquad
H_i:=\nabla^2 f_i.
\end{equation}
All workers participate synchronously, and local gradients are
communicated exactly.
\end{assumption}

The local smoothness bounds imply a Frobenius-norm
Hessian-Lipschitz bound for the aggregate objective. Indeed,
\[
\|H(x)-H(y)\|_F
\le \sum_{i=1}^n p_i\|H_i(x)-H_i(y)\|_F
\overset{\eqref{eq:local-assumptions}}{\le}
\left(\sum_{i=1}^n p_iL_i\right)\|x-y\|.
\]
Consequently, the Taylor estimates used in
Section~\ref{sec:one-tracker} hold with any known
$
\sigma\ge\frac12\sum_{i=1}^n p_iL_i.
$
More generally, any independently known positive constant
$\sigma$ satisfying those aggregate Taylor estimates may be used.

The following parameters determine the local tracking-error bounds
and the matrix used in the server's linear solve.

\begin{definition}[Distributed parameters]
\label{def:distributed}
Choose
\[
q_{\max}\eqdef\max_{1\le i\le n}q_i,
\qquad q_{\max}<\theta<1,
\]
and define
\begin{equation}
\label{eq:distributed-constants}
m_i\eqdef\frac{q_iL_i}{\theta-q_i},\qquad
\overline m\eqdef\sum_{i=1}^n p_i m_i,\qquad
Z_k\eqdef\sum_{i=1}^n p_iZ_{i,k}.
\end{equation}
For the projection-based variant, set $B_k=\Pi_+(Z_k)$ and choose
$a>0$ such that $a^2>\sigma/3+\overline m/2$.
For the projection-free variant, choose $a>0$ such that $a^2>\sigma/3$
and set
\begin{equation}
\label{eq:distributed-shift}
\delta_k\eqdef\min\left\{
\sum_{i=1}^n p_i\|Z_{i,k}-H_i(x_k)\|_F,
\frac{\overline m}{a}t_k\right\},
\qquad B_k=\frac{Z_k+Z_k^\top}{2}+\delta_kI.
\end{equation}
\end{definition}

The common memory factor satisfies $\theta>q_{\max}$, and the
local constants enter the aggregate tracking bound through $\overline m$.

\subsection{Distributed algorithm}

Initially, each worker sends its exact local Hessian and gradient.
Thereafter, the server broadcasts the new iterate and each worker
returns one exact gradient and one compressed Hessian correction.
For the projection-free variant, each worker also sends the scalar
$\|Z_{i,k}-H_i(x_k)\|_F$ in the same response. These norms are zero
at initialization. The server stores the weighted aggregate tracker
and updates it by adding the weighted corrections.

The projection or diagonal shift is applied after aggregation. This
distinction matters because a local Hessian may be indefinite even
though convexity of $f$ guarantees that the aggregate Hessian is PSD.

\begin{algorithm}[H]
\caption{Distributed regularized Newton with EF21 Hessian updates}
\label{alg:RNAdistributed}
\begin{algorithmic}[1]
\Require $x_0$ with $\nabla f(x_0)\ne0$, weights $p_i$, local constants
$L_i,q_i$, and an aggregate Taylor constant $\sigma$; a choice of
variant and parameters $\theta,a,m_i,\overline m$ as in
Definition~\ref{def:distributed}.
\State Server broadcasts $x_0$.
\State Each worker $i$ sets $Z_{i,0}=H_i(x_0)$ and sends
$Z_{i,0}$ and $\nabla f_i(x_0)$.
\State Server forms
$Z_0=\sum_i p_iZ_{i,0}$,
$g_0=\sum_i p_i\nabla f_i(x_0)$, and
$t_0=\sqrt{\|g_0\|}$.
\For{$k=0,1,2,\ldots$}
    \If{using the projection-based variant}
        \State Server sets $B_k=\Pi_+(Z_k)$.
    \Else
        \State Server sets $\delta_k$ and $B_k$ by
        \eqref{eq:distributed-shift}, using the local error norms.
    \EndIf
    \State Server solves $(B_k+at_kI)s_k=-g_k$ and broadcasts
    $x_{k+1}=x_k+s_k$.
    \State Each worker $i$ computes
    \[
    U_{i,k+1}
    =\mathcal C_{i,k}\bigl(H_i(x_{k+1})-Z_{i,k}\bigr).
    \]
    \State Each worker $i$ sets
    $Z_{i,k+1}=Z_{i,k}+U_{i,k+1}$ and sends
    $U_{i,k+1}$, $\nabla f_i(x_{k+1})$, and, for the projection-free
    variant, $\|Z_{i,k+1}-H_i(x_{k+1})\|_F$.
    \State Server updates
    \[
    Z_{k+1}=Z_k+\sum_i p_iU_{i,k+1},
    \qquad
    g_{k+1}=\sum_i p_i\nabla f_i(x_{k+1}).
    \]
    \State Server sets
    $t_{k+1}=\max\{\sqrt{\|g_{k+1}\|},\theta t_k\}$.
\EndFor
\end{algorithmic}
\end{algorithm}

Each iteration has one broadcast phase and one worker-response
phase. The scalar error norms use the Hessians already evaluated
for the tracker updates.

\subsection{Local tracking and global convergence}

The local tracking bounds yield the same estimates for $B_k$
as in Section~\ref{sec:one-tracker}, with $m=\overline m$.
The descent and convergence proofs then apply to both variants.

\begin{theorem}[Distributed rate]
\label{thm:distributed}
Under Assumption~\ref{ass:local-assumptions}, suppose that
$\nabla f(x_0)\ne0$ and let Algorithm~\ref{alg:RNAdistributed} use
the parameters in Definition~\ref{def:distributed}. Then either
variant is well defined, and for every $k\ge0$,
\begin{equation}
\label{eq:distributed-invariant}
\|Z_{i,k}-H_i(x_k)\|_F\le\frac{m_i}{a}t_k,\qquad
\|Z_k-H_k\|_F\le\frac{\overline m}{a}t_k.
\end{equation}
The projection-based variant satisfies
$\|B_k-H_k\|_{\mathrm{op}}\le(\overline m/a)t_k$; the projection-free
variant satisfies $0\preceq B_k-H_k\preceq(2\overline m/a)t_kI$.

Set $m=\overline m$ in \eqref{eq:combined-constant}, choose
$0<w<(256/27)^{1/3}$, and define $\eta,\Gamma,\Phi_k,Q$ by
\eqref{eq:potential}. Then
\begin{equation}
\label{eq:distributed-rate}
\begin{aligned}
f(x_k)-f(x^\star)&\le
\left(\Phi_0^{-1/2}+\frac{\Gamma k}{2Q^{3/2}}\right)^{-2}
=O(k^{-2}),\\
\limsup_{k\to\infty}k^2\bigl(f(x_k)-f(x^\star)\bigr)
&\le\frac{4D^3}{\Gamma^2}.
\end{aligned}
\end{equation}
The progress estimates in Lemmas~\ref{lem:progress} and~\ref{lem:combined}
hold with $m=\overline m$. For fixed $\theta$ and $\sigma>0$, the optimized
choices in Proposition~\ref{prop:optimalconsts} also remain valid with
this substitution.
\end{theorem}

\begin{proof}
The exact gradient updates give $g_k=\nabla f(x_k)$, while the
memory update gives $\|\nabla f(x_k)\|\le t_k^2$ and
$t_k\ge\theta^kt_0>0$. Convexity of $f$ gives
$H_k=\sum_i p_iH_i(x_k)\succeq0$.

We prove the tracking bounds and well-definedness by induction.
At initialization, $Z_{i,0}=H_i(x_0)$ and $Z_0=\sum_i p_iZ_{i,0}$.
Suppose the local bounds in \eqref{eq:distributed-invariant} and
$Z_k=\sum_i p_iZ_{i,k}$ hold. The triangle inequality and the
induction hypothesis give
\begin{equation}
\label{eq:aggregate-error}
\|Z_k-H_k\|_F
\le\sum_i p_i\|Z_{i,k}-H_i(x_k)\|_F
\le\frac{t_k}{a}\sum_i p_i m_i
\overset{\eqref{eq:distributed-constants}}{=}\frac{\overline m}{a}t_k.
\end{equation}
For the projection-based variant, $B_k\succeq0$ by definition and
\[
\|B_k-H_k\|_{\mathrm{op}}\le\|B_k-H_k\|_F
\overset{\eqref{eq:projection}}{\le}\|Z_k-H_k\|_F
\overset{\eqref{eq:aggregate-error}}{\le}\frac{\overline m}{a}t_k.
\]
For the projection-free variant, \eqref{eq:distributed-shift} and
\eqref{eq:aggregate-error} give
$\delta_k=\sum_i p_i\|Z_{i,k}-H_i(x_k)\|_F$. Hence
\[
\|Z_k-H_k\|_F
\overset{\eqref{eq:aggregate-error}}{\le}\delta_k
\overset{\eqref{eq:aggregate-error}}{\le}\frac{\overline m}{a}t_k.
\]
Lemma~\ref{lem:shift}, with $m=\overline m$, therefore gives
$0\preceq B_k-H_k\preceq(2\overline m/a)t_kI$.
Thus both variants have $B_k+at_kI\succ0$, and
\begin{equation}
\label{eq:distributed-step-bound}
\|s_k\|
\overset{\eqref{eq:newton-step}}{\le}\frac{\|\nabla f(x_k)\|}{at_k}
\overset{\eqref{eq:tk}}{\le}\frac{t_k}{a}.
\end{equation}
The next iterate and the worker updates are therefore well defined.
Using the induction hypothesis,
\begin{equation}
\label{eq:distributed-tracking}
\begin{aligned}
\|Z_{i,k+1}-H_i(x_{k+1})\|_F
&\overset{\eqref{eq:local-assumptions}}{\le}
q_i\|H_i(x_{k+1})-Z_{i,k}\|_F\\
&\overset{\eqref{eq:local-assumptions}}{\le}
q_i\bigl(L_i\|s_k\|+\|Z_{i,k}-H_i(x_k)\|_F\bigr)\\
&\overset{\eqref{eq:distributed-step-bound}}{\le}
\frac{q_i(L_i+m_i)}{a}t_k
\overset{\eqref{eq:distributed-constants}}{=}\frac{m_i\theta}{a}t_k
\overset{\eqref{eq:tk}}{\le}\frac{m_i}{a}t_{k+1}.
\end{aligned}
\end{equation}
The additive updates also give
\begin{equation}
\label{eq:server-consistency}
Z_{k+1}=Z_k+\sum_i p_iU_{i,k+1}
=\sum_i p_i(Z_{i,k}+U_{i,k+1})=\sum_i p_iZ_{i,k+1}.
\end{equation}
This completes the induction.

The aggregate Taylor estimates \eqref{eq:taylor-gradient} and
\eqref{eq:taylor-function} follow from
Assumption~\ref{ass:local-assumptions} and the choice of $\sigma$.
Together with \eqref{eq:newton-step} and the bounds just proved,
they give all the inequalities used in Lemmas~\ref{lem:progress}
and~\ref{lem:combined}, with $m=\overline m$.
The common memory update then permits the proof of
Theorem~\ref{thm:rate} to apply unchanged, giving
\eqref{eq:distributed-rate} and $\Phi_k\to0$.
Proposition~\ref{prop:optimalconsts} follows from the same formulas
for $A$ and $\zeta$.
\end{proof}

\subsection{Local superlinear convergence}

\begin{corollary}[Distributed local convergence]
\label{cor:distributed-local}
Under the assumptions of Theorem~\ref{thm:distributed}, suppose that
$H(x^\star)\succ0$. Then both distributed variants converge to
$x^\star$ and satisfy \eqref{eq:local-superlinear} unless the minimizer
is reached in finitely many iterations. Moreover, \eqref{eq:memory-active}
and \eqref{eq:local-explicit} hold with $m=\overline m$.
\end{corollary}

\begin{proof}
Theorem~\ref{thm:distributed} gives $\Phi_k\to0$, initial-sublevel-set
containment, and the same bounds on $B_k-H_k$ and the next gradient
norm as in the single-tracker analysis with $m=\overline m$.
The proof of Theorem~\ref{thm:local} therefore applies verbatim with
this substitution.
\end{proof}

%% file: NumericalExpProposed.tex
\begingroup
\renewcommand{\imad}[1]{{\color{black}#1}}
\section{Numerical experiments}
\label{sec:experiments}

We study scalar memory and Hessian compression in
Algorithm~\ref{alg:RNA}, compare EF21 (projected) and EF21-PF
(projection-free) with standard solvers, and measure communication
and elapsed time for Algorithm~\ref{alg:RNAdistributed}.
\imad{On \texttt{mushrooms}, we also compare EF21 and EF21-PF at the
same regularization coefficient.}

\begin{table}[!htbp]
\centering\small
\caption{Problem sizes and iteration limits for the objective-gap experiments.}
\label{tab:exp-problems}
\smallskip
\begin{tabular}{@{}lrrcr@{}}
\toprule
Problem & Samples $N$ & Variables $d$ & Ridge $\mu$ & Iterations \\
\midrule
\texttt{w8a} & 49\,749 & 300 & $10^{-10}$ & 200 \\
\texttt{mushrooms} & 8\,124 & 112 & $10^{-10}$ & 200 \\
\texttt{ad} & 3\,279 & 1\,558 & $10^{-3}$ & 500 \\
Log-sum-exp, $\rho=0.5$ & 500 & 200 & 0 & 5\,000 \\
Log-sum-exp, $\rho=0.25,0.05$ & 500 & 200 & 0 & 4\,000 \\
\bottomrule
\end{tabular}
\end{table}

\subsection{Test problems and implementation}
\label{sec:experimental-setup}

\smartparagraph{Logistic regression.}
For \texttt{w8a} and \texttt{mushrooms} from LIBSVM\footnote{\url{https://www.csie.ntu.edu.tw/~cjlin/libsvmtools/datasets/binary.html}}
and the UCI Internet Advertisements dataset (\texttt{ad}),\footnote{\url{https://archive.ics.uci.edu/dataset/51/internet+advertisements}}
we minimize
\[
 f(x)=\frac1N\sum_{j=1}^N\log\!\left(1+\exp(-y_j a_j^\top x)\right)
 +\frac{\mu}{2}\|x\|_2^2,\qquad y_j\in\{-1,1\}.
\]
On \texttt{ad}, we rescale the three continuous features to $[-1,1]$,
replace missing values by zero and keep binary features unchanged.
For the parameter and compression tests, the Hessian Lipschitz bound in
Frobenius norm is
\begin{equation}
 L=\frac{1}{6\sqrt3\,N}\sum_{j=1}^N\|a_j\|_2^3.
 \label{eq:experimental-row-norm-bound}
\end{equation}
\imad{Indeed, the third derivative of the scalar logistic loss
is bounded in absolute value by $1/(6\sqrt{3})$. Each observation
contributes a factor $\|a_j\|_2$ from the change in the margin and
$\|a_ja_j^\top\|_F=\|a_j\|_2^2$ from the Hessian.}

\smartparagraph{Log-sum-exp.}
We also minimize
\[
 f_\rho(x)=\rho\log\!\left(\sum_{j=1}^N
 \exp\!\left(\frac{a_j^\top x-b_j}{\rho}\right)\right),
 \qquad \rho\in\{0.5,0.25,0.05\}.
\]
Using seed $42$, we draw the feature entries uniformly from $[-1,1]$
and the offsets from a Gaussian distribution with mean $-1$ and variance one.
For each $\rho$, we subtract the softmax-weighted mean at the origin from
the feature vectors, so $x^\star=0$. We use $L_{\mathrm{EF}}=2R^3/\rho^2$,
where $R=\max_j\|a_j-\bar a\|_2$ and $\bar a=N^{-1}\sum_j a_j$.

\smartparagraph{Initialization and evaluation.}
We start at $0.5\mathbf{1}_d$ for \texttt{w8a} and \texttt{mushrooms},
at zero for \texttt{ad}, and at a Gaussian vector with covariance $0.25I$
and seed $0$ for log-sum-exp. Each tracker starts at the exact Hessian.
For the gap $f(x_k)-f_{\mathrm{ref}}$, $f_{\mathrm{ref}}$ is the value at a
high-accuracy quasi-Newton solution for logistic regression and $f_\rho(0)$
for log-sum-exp.
We plot small gaps at a positive floor.
\imad{We therefore use the gradient norm to assess accuracy
once a curve reaches this floor.}
The runs in Table~\ref{tab:exp-problems} stop early if $\|\nabla f(x_k)\|_2\le10^{-12}$.
Unless otherwise stated, timing experiments use the target
\begin{equation}
 \frac{\|\nabla f(x_k)\|_2}{\|\nabla f(x_0)\|_2}\leq10^{-4}.
 \label{eq:experimental-gradient-target}
\end{equation}
\imad{For EF21 and EF21-PF, reaching the target for the first time
at $x_k$ requires $k$ linear solves.}
We use double precision and one thread per process on Toubkal nodes with two
28-core Intel Xeon Platinum 8276L processors and 192~GB of RAM~\citep{kissami2025toubkal}.

\ifdefined\SectionFourPreview\clearpage\fi

\begin{figure}[t]
\centering
\includegraphics[width=\linewidth,trim=70bp 1025.4bp 66bp 65bp,clip]{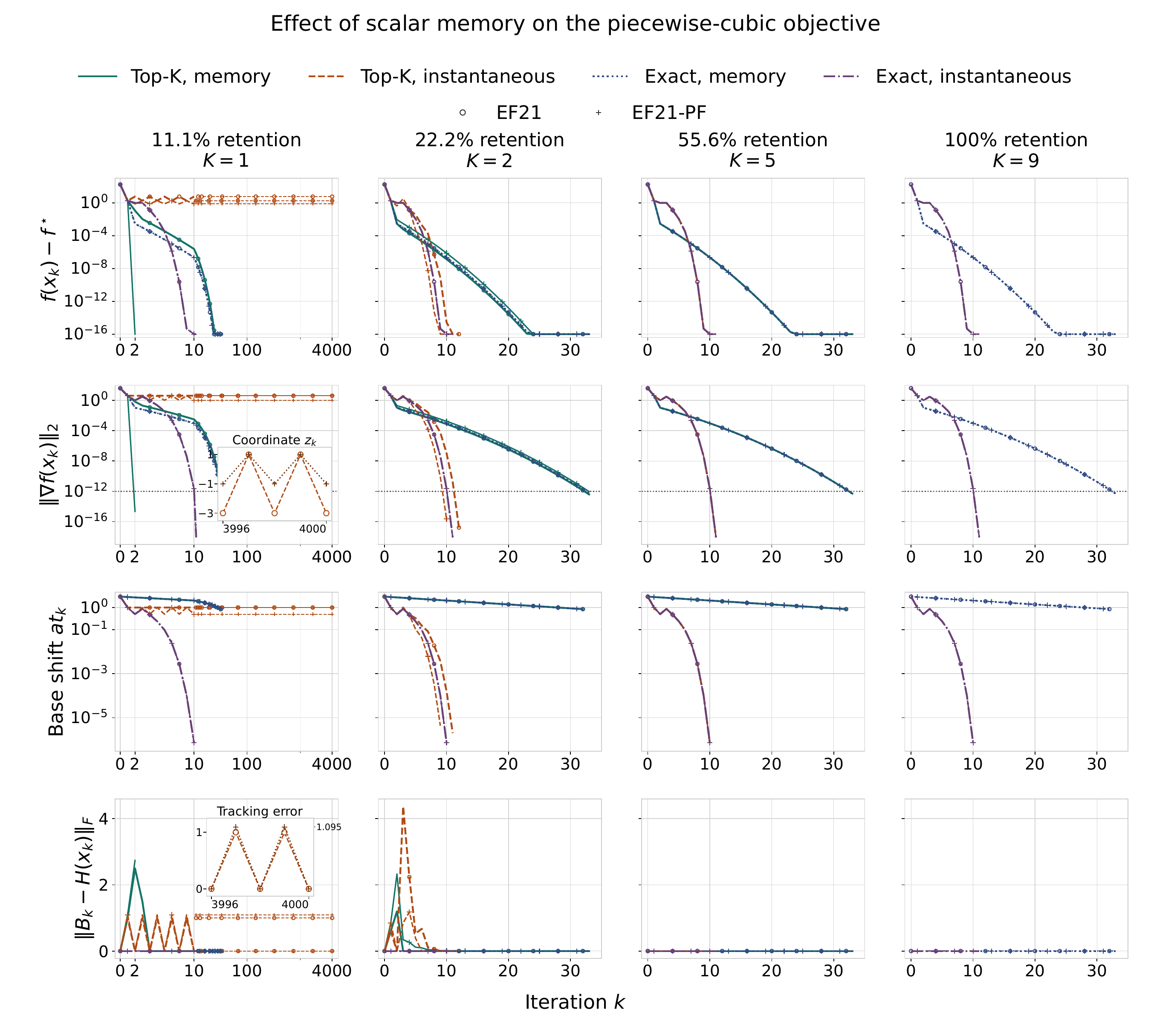}\par
\nointerlineskip
\includegraphics[width=.328\linewidth,trim=30bp 755.4bp 886bp 196bp,clip]{New_figures/controlled_memory_four_retention.pdf}\hfill
\includegraphics[width=.328\linewidth,trim=30bp 523.4bp 886bp 421bp,clip]{New_figures/controlled_memory_four_retention.pdf}\hfill
\includegraphics[width=.328\linewidth,trim=30bp 57.4bp 886bp 888bp,clip]{New_figures/controlled_memory_four_retention.pdf}\par
\nointerlineskip
\includegraphics[width=.134\linewidth,trim=570bp 18.4bp 571bp 1112bp,clip]{New_figures/controlled_memory_four_retention.pdf}
\caption{Scalar memory breaks both Top-1 cycles on the piecewise-cubic
objective. \imad{We use $a=0.5$, below the sufficient thresholds
of $152.91$ for EF21 and $11.88$ for EF21-PF.}
The objective gap is plotted down to $10^{-16}$. The dotted
horizontal line marks $\|\nabla f(x_k)\|_2=10^{-12}$. Beyond $k=10$ the
iteration axis is logarithmic and odd and even iterates are plotted separately.
The insets show the last five iterates of the instantaneous rule.}
\label{fig:exp-controlled}
\end{figure}

\subsection{Effect of scalar memory}
\label{sec:experiment-memory}

We apply entrywise Top-$K$ to Hessian corrections. For retention fraction $p$,
$K=\lceil pd^2\rceil$ and $q=\sqrt{1-K/d^2}$. We use $\sigma=L/2$ throughout.
The rule in~\eqref{eq:tk} limits the decrease of the shift through
$t_k\ge\theta t_{k-1}$. At fixed $a$ and $K$, we compare it with the
instantaneous rule $t_k=\sqrt{\|\nabla f(x_k)\|_2}$ in
Figure~\ref{fig:exp-controlled}.
\imad{The guarantees in Theorems~\ref{thm:rate} and~\ref{thm:distributed}
apply to the rule with memory.}

\smartparagraph{Piecewise-cubic objective.}
With AI assistance, we constructed a convex objective for which the steps of
both methods can be computed explicitly. Set $d=3$, $c=\sqrt{3/2}$, and $F(0)=F'(0)=0$. Define $h=F''$ by linear interpolation at the knots below and by constant continuation at either end.
\begin{center}
\setlength{\tabcolsep}{5pt}
\begin{tabular}{@{}l*{12}{c}@{}}\toprule
$z$ & $-\frac{23}2$ & $-\frac{31}4$ & $-4$ & $-\frac{11}4$ & $-2$ & $-\frac54$ & $-\frac58$ & $-\frac38$ & $0$ & $\frac{13}{16}$ & $\frac78$ & $\frac{15}{16}$\\[2pt]
$h(z)$ & $0$ & $\frac{187}{20}$ & $0$ & $0$ & $4$ & $0$ & $0$ & $2$ & $2$ & $6$ & $\frac{39}5$ & $\frac45$\\\bottomrule
\end{tabular}
\end{center}
Starting from $x_0=-(23/2)e_1$, we minimize
\[
 f(x)=\tfrac14\sum_{\epsilon=\pm1}
 \big[F(x_1+\epsilon\,2x_2)+F(x_1+\epsilon\,c x_3)\big].
\]
Since $h$ is continuous and nonnegative, $f$ is convex, twice continuously differentiable, and piecewise cubic. The four directions span $\mathbb R^3$ and $h(0)>0$, so the origin is the unique minimizer and $f(0)=0$. The largest absolute slope of $h$ is $112$. Averaging $112\|v\|_2^3$ over the four directions $v$ gives the Frobenius-norm Hessian-Lipschitz bound $L=56[5^{3/2}+(5/2)^{3/2}]$.

We take $a=1/2$ and $\theta=24/25>\sqrt{8/9}$ and allow $4\,000$
iterations. \imad{For Top-1, $q=\sqrt{8/9}$ and $L\simeq847.46$.
The sufficient conditions in Algorithm~\ref{alg:RNA} require
$a>\sqrt{L/6+m/2}\simeq152.91$ for EF21 and
$a>\sqrt{L/6}\simeq11.88$ for EF21-PF. The example thus tests both
variants below their respective thresholds.} On the axis $x=ze_1$,
the gradient is $F'(z)e_1$ and the Hessian is
$h(z)\operatorname{diag}(1,2,3/4)$.
\imad{Integrating $h$ from $-23/2$ to $0$ gives
$F'(-23/2)=-625/16$. Since $h(-23/2)=0$ and $at_0=25/8$, the
first step has length $25/2$.} Both methods first reach $z=1$,
where $F'(1)=4$ and Top-1 retains only the second diagonal entry, giving $Z_1=\operatorname{diag}(0,8/5,0)$.
\imad{The two omitted entries give a Frobenius error of
$\sqrt{(4/5)^2+(3/5)^2}=1$. For either choice of $t_1$, the cap
$(m/a)t_1$ exceeds this error.}

With the instantaneous rule, $at_1=1$, so EF21 moves to $z=-3$.
For EF21-PF, $\delta_1=1$ gives $at_1+\delta_1=2$, so the next point
is $z=-1$. At both points the Hessian and updated tracker vanish.
Since $F'(-3)=-4$ and $F'(-1)=-1$, both methods return to $z=1$
with the same tracker and shift as before. Each cycle repeats exactly.

With scalar memory, $t_1=\theta t_0=6$ and $at_1=3$.
For EF21-PF, $at_1+\delta_1=4$, so the next point is the minimizer. EF21 moves to $z=-1/3$ and reaches the gradient tolerance at
iteration $34$. With exact updates, both variants reach the tolerance in
$33$ iterations with memory and $11$ without it.

\ifdefined\SectionFourPreview\clearpage\fi

\begin{figure}[t]
\centering
\begin{minipage}{.89\linewidth}
\centering
\includegraphics[width=.878\linewidth,trim=266bp 591bp 268bp 45bp,clip]{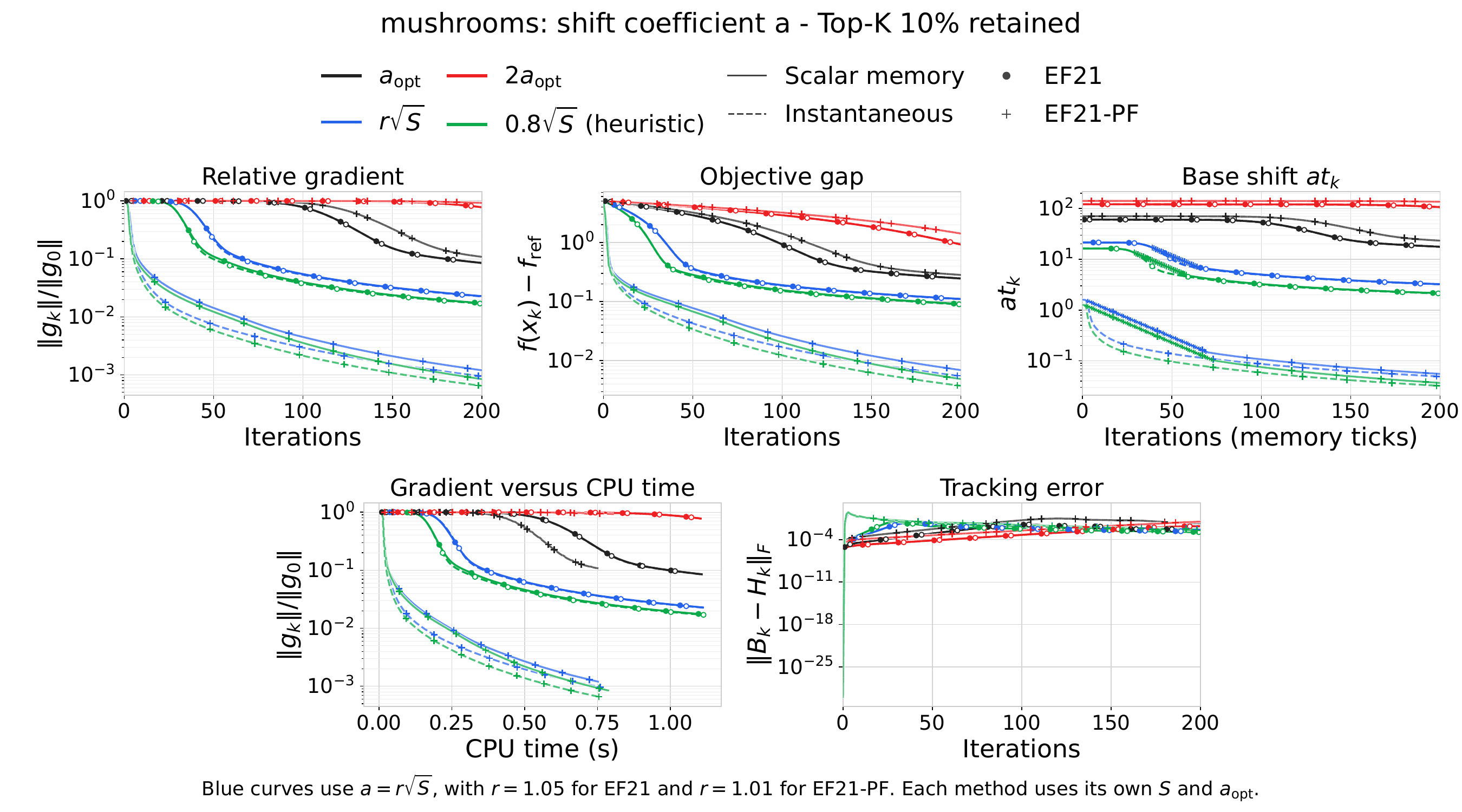}\par
\smallskip
{\small\makebox[.49\linewidth]{Objective gap ($0.1\%$ retained)}\hfill
\makebox[.49\linewidth]{Objective gap ($10\%$ retained)}\par}
\nointerlineskip
\includegraphics[width=.49\linewidth,trim=450bp 315bp 421bp 169bp,clip]{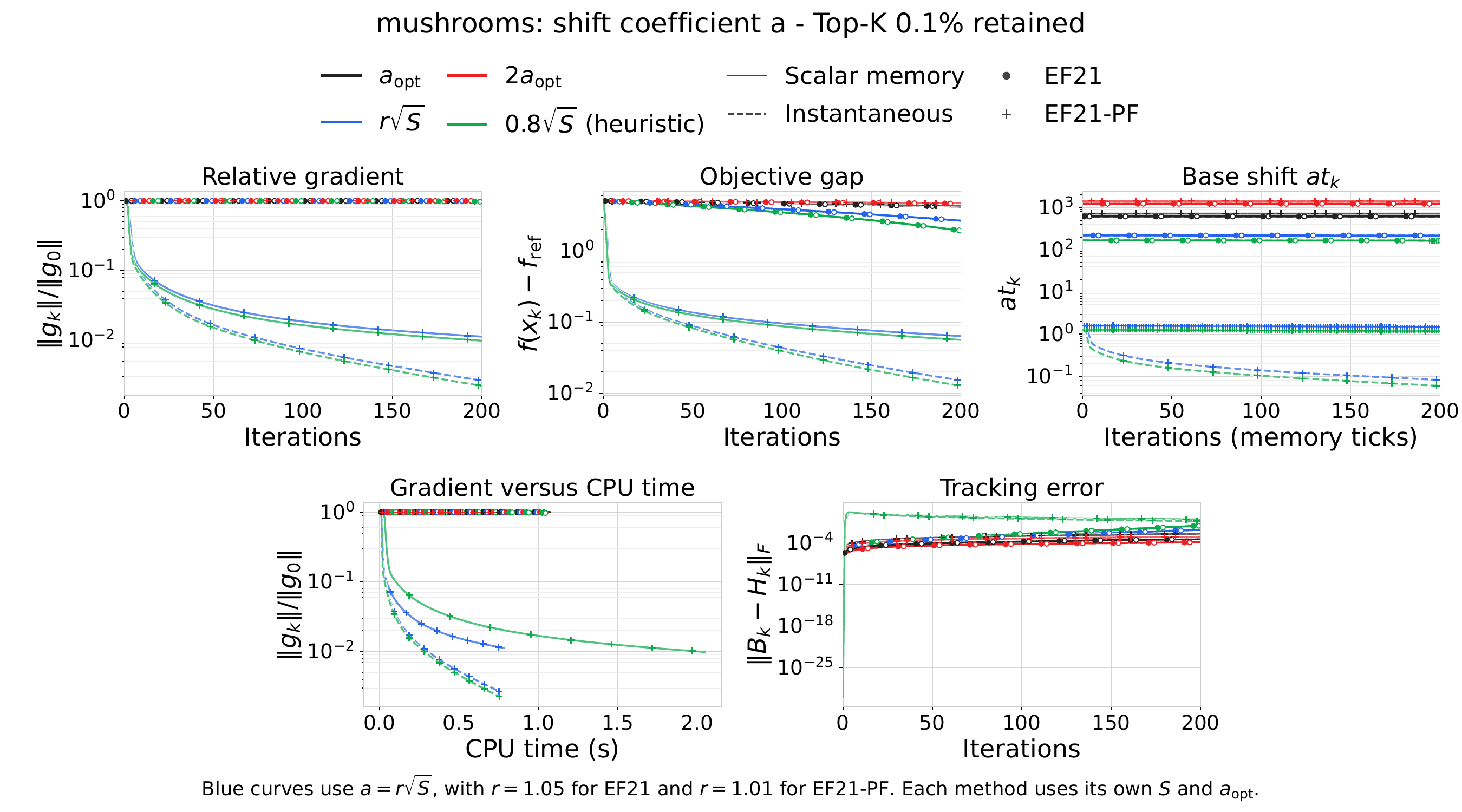}\hfill
\includegraphics[width=.49\linewidth,trim=450bp 315bp 421bp 169bp,clip]{New_figures/logistic_mushrooms_keep_10_coefficient.pdf}\par
\smallskip
\includegraphics[width=.972\linewidth,trim=130bp 633bp 124bp 45bp,clip]{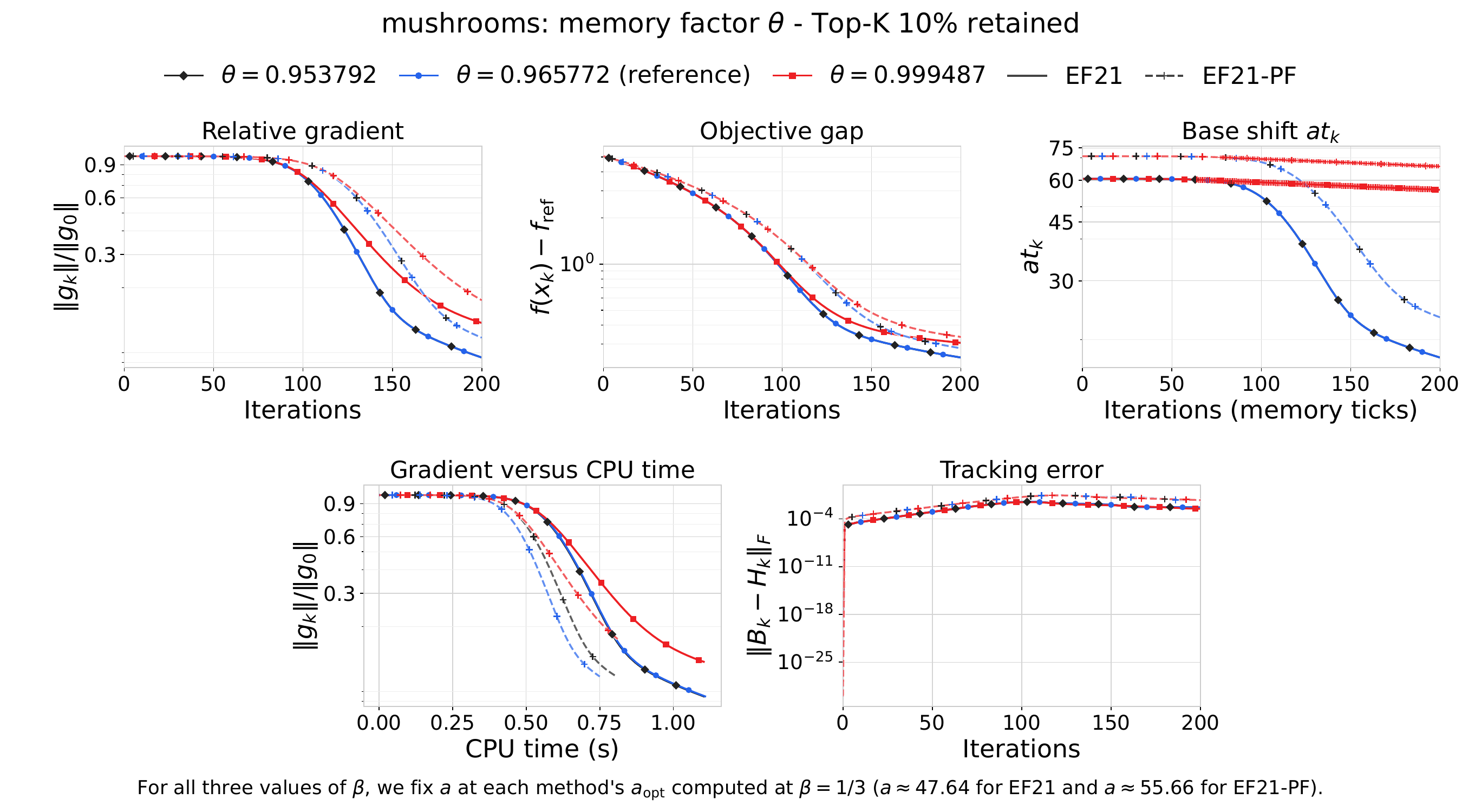}\par
\nointerlineskip
\includegraphics[width=.975\linewidth,trim=450bp 339bp 0bp 100bp,clip]{New_figures/logistic_mushrooms_keep_10_theta_relative.pdf}
\end{minipage}
\caption{Parameter choices on \texttt{mushrooms}. The upper panels vary
$a$ at $\beta=1/3$, with and without scalar memory. The lower panels vary
$\beta$ at $10\%$ retention with memory. \imad{Each method keeps
its own $a_{\mathrm{opt}}$ computed at $\beta=1/3$.} Ticks mark steps
at which memory is active.
The total shift in EF21-PF is $at_k+\delta_k$.}

\label{fig:exp-mushrooms-coefficient-low}
\end{figure}

\subsection{Choice of regularization parameters}
\label{sec:experiment-parameters}

On \texttt{mushrooms}, we vary $a$ and $\theta$ separately over $200$
iterations. We use $0.1\%$ and $10\%$ retention for the coefficient study.
At $50\%$, all $6\,202$ possible nonzeros already fit in the $6\,272$
retained entries. In this study and the preceding example, EF21 uses an
eigendecomposition for the projection and the shifted solve. EF21-PF
uses a Cholesky factorization of the symmetrized tracker plus $(at_k+\delta_k)I$.

We set $\theta_\beta=q+\beta(1-q)$ and denote by $S_\beta$ the value of
$S$ in~\eqref{eq:constants} at $\theta=\theta_\beta$. For fixed $\theta$,
$a_{\mathrm{opt}}$ and $w$ in~\eqref{eq:aw} maximize $\Gamma$ by
Proposition~\ref{prop:optimalconsts}. We use each method's own $S$ and $T$.
\imad{Maximizing $\Gamma$ sharpens the asymptotic bound
in~\eqref{eq:rate}. The coefficient giving the smallest gap after
$200$ iterations can be different.}

\smartparagraph{Shift coefficient.}
At $\beta=1/3$, we test $0.8\sqrt S$, $r\sqrt S$, $a_{\mathrm{opt}}$
and $2a_{\mathrm{opt}}$, with $r=1.05$ for EF21 and $r=1.01$ for EF21-PF.
Only $0.8\sqrt S$ falls below the threshold $\sqrt S$.
With memory, reducing $a$ from $a_{\mathrm{opt}}$ to $r\sqrt S$ at
$0.1\%$ retention reduces the final gap from $4.33$ to $0.0636$ for
EF21-PF and from $4.21$ to $2.67$ for EF21. At $10\%$ the corresponding
reductions are from $0.282$ to $0.00690$ and from $0.245$ to $0.111$
(Figure~\ref{fig:exp-mushrooms-coefficient-low}).
\imad{At $10\%$ retention and $a=r\sqrt S$, switching from scalar
memory to the instantaneous rule reduces the gap after $200$ iterations
from $0.00690$ to $0.00545$ for EF21-PF and from $0.111$ to $0.110$ for EF21.}

\smartparagraph{Memory factor.}
At $10\%$ retention, we fix $a=a_{\mathrm{opt}}$ computed for $\beta=1/3$ and test
$\beta=0.1,1/3,0.99$. For EF21, raising $\beta$ from $1/3$ to $0.99$
increases the final shift from $17.7$ to $56.2$ and the gap from $0.245$
to $0.306$. At $\beta=0.99$, memory is active on $136$ steps and
$\|Z_k-H(x_k)\|_F$ stays below $0.66\%$ of the bound $(m/a)t_k$
in~\eqref{eq:invariant}. In EF21-PF, $\theta$ also enters the cap
$(m/a)t_k$ on $\delta_k$. \imad{By Lemma~\ref{lem:memory},
the tracking error already satisfies this bound under the memory
rule. Hence the cap leaves the measured error unchanged.}

\ifdefined\SectionFourPreview\clearpage\fi

\begin{table}[t]
\centering\small
\caption{CPU time in seconds to reach~\eqref{eq:experimental-gradient-target}.
Both EF21 variants use exact Hessian updates. Bold entries identify the
shortest time among the four regularized Newton methods in each column.}

\label{tab:exp-solvers}
\setlength{\tabcolsep}{5pt}
\renewcommand{\arraystretch}{1.14}
\smallskip
\begin{tabular*}{\linewidth}{@{\extracolsep{\fill}}lrrrrrr@{}}
\toprule
&\multicolumn{3}{c}{Logistic regression}&\multicolumn{3}{c}{Log-sum-exp}\\
\cmidrule(lr){2-4}\cmidrule(l){5-7}
Method & \texttt{w8a} & \texttt{mushrooms} & \texttt{ad} &
$\rho=0.5$ & $\rho=0.25$ & $\rho=0.05$\\
\midrule
\multicolumn{7}{@{}l}{\emph{Regularized Newton methods}}\\[1pt]
EF21              & \textbf{246.41} & \textbf{3.92} & \textbf{5.28} & 2.84 & 15.38 & 15.09\\
EF21-PF           & 383.27 & 4.61 & 6.78 & \textbf{2.36} & \textbf{13.77} & \textbf{10.11}\\
Global Newton     & 721.37 & 8.32 & 53.07 & 3.90 & 19.42 & 29.86\\
Cubic Newton      & 874.36 & 12.51 & 371.78 & 28.86 & 151.00 & 529.90\\
\midrule
\multicolumn{7}{@{}l}{\emph{Other methods (for reference)}}\\[1pt]
Newton--Armijo    & 7.80 & 0.16 & 2.50 & 0.10 & --- & ---\\
GD                & 2393.28 & 97.31 & 14.79 & 58.19 & 1245.90 & 2106.20$^{*}$\\
Nesterov          & 44.45 & 2.42 & 2.09 & 0.89 & 4.32 & 8.41\\
GD--Armijo        & 14.36 & 0.76 & 0.59 & 0.62 & 16.27 & 3.84\\
Nesterov--Armijo  & 6.00 & 0.31 & 2.11 & 0.33 & 1.36 & 0.53\\
\bottomrule
\end{tabular*}\par
\smallskip
\begin{minipage}{\linewidth}\footnotesize
$^{*}$ GD reached the limit of $5\times10^6$ iterations before attaining
the target. Dashes indicate that the initial Newton--Armijo line search
failed after $51$ trials.
\end{minipage}
\end{table}

\subsection{Sequential benchmarks and Hessian compression}
\label{sec:experiment-single-comparison}

\smartparagraph{Comparison with standard solvers.}
On all six problems, both EF21 variants reach~\eqref{eq:experimental-gradient-target}
in less CPU time than Cubic Newton and Global Newton
(Table~\ref{tab:exp-solvers}). Among the four regularized Newton
methods, EF21 is fastest on all three logistic problems and EF21-PF
on all three log-sum-exp problems. An Armijo method gives the shortest
time overall on each problem.

Sequential CPU times start after the first objective and gradient
evaluation at $x_0$ and exclude setup and parameter selection.

Gradient descent (GD) and restarted Nesterov use step size $1/L_g$,
where $L_g$ estimates the Lipschitz constant of the gradient.
All three Armijo methods halve rejected steps. GD--Armijo and
Newton--Armijo use sufficient-decrease constant $1/2$.
Cubic Newton adds $(L/6)\|s\|_2^3$ to the quadratic model.
Global Newton of \citet{Mishchenko2023} uses the shift
$\sqrt{L\|\nabla f(x_k)\|_2/2}$. For this comparison we take
$L=\max_j\|a_j\|_2\,\|A\|_2^2/(6\sqrt{3}\,N)$ for logistic regression,
where $A$ has rows $a_j^\top$, and $L=L_{\mathrm{EF}}$ for log-sum-exp.

Both EF21 variants use Hessian--vector products and SciPy's conjugate
gradient solver with a requested relative tolerance of $10^{-14}$ and a
residual check. At $q=0$, $m=\delta_k=0$ and $S=L/6$ in both methods.
Identical $a$ and $\theta$ therefore give the same iterates in exact
arithmetic. We tune the two methods separately.
\imad{Their CPU times in Table~\ref{tab:exp-solvers} thus
reflect the choice of parameters and the implementation of the same
exact-Hessian step.}

We select $(a,\theta)$ by the objective value after $200$ iterations for
logistic regression ($500$ for EF21-PF on \texttt{ad}) and $1\,500$ for
log-sum-exp. The grid uses $\theta\in\{0.1,0.2,\ldots,0.9\}$ and
$a/\sqrt S\in\{1.05,2,3.42703,6\}$ for EF21 and
$\{1.01,1.05,2,6\}$ for EF21-PF. For EF21 on \texttt{ad} we use
$\theta\in\{0.1,0.5\}$ and ratios $1.05,1.5,2,3$.
All six problems yield $\theta=0.1$, with $a=1.05\sqrt{L/6}$ for
EF21 and $a=1.01\sqrt{L/6}$ for EF21-PF.

For example, on \texttt{ad}, EF21 and EF21-PF take $5.28$ and $6.78$~s,
respectively, compared with $53.07$~s for Global Newton and $371.78$~s
for Cubic Newton. On log-sum-exp with $\rho=0.05$, the corresponding
times are $15.09$, $10.11$, $29.86$ and $529.90$~s.

\ifdefined\SectionFourPreview\clearpage\fi

\begin{table}[t]
\centering\small
\caption{Values of $\beta$ for EF21 by retention level. The MPI runs at
$0.1\%$ reuse the $1\%$ choice. The log-sum-exp tests are sequential.}
\label{tab:exp-compression-beta}
\smallskip
\begin{tabular*}{\linewidth}{@{\extracolsep{\fill}}lccrrr@{}}
\toprule
& Sequential & MPI & \multicolumn{3}{c}{Sequential and MPI} \\
\cmidrule(lr){2-2}\cmidrule(lr){3-3}\cmidrule(l){4-6}
Problem & $0.1\%$ & $0.1\%,\;1\%$ & $10\%$ & $50\%$ & $100\%$ \\
\midrule
\texttt{w8a}       & 0.9 & 0.9 & 0.7 & 0.8 & 0.1 \\
\texttt{mushrooms} & 0.9 & 0.9 & 0.6 & 0.8 & 0.1 \\
\texttt{ad}        & 0.9 & 0.4 & 0.8 & 0.9 & 0.1 \\
Log-sum-exp, $\rho=0.5,0.25$ & 0.6 & --- & 0.9 & 0.9 & 0.1 \\
Log-sum-exp, $\rho=0.05$ & 0.9 & --- & 0.9 & 0.9 & 0.1 \\
\bottomrule
\end{tabular*}
\end{table}

\begin{figure}[t]
\centering
\includegraphics[width=\linewidth]{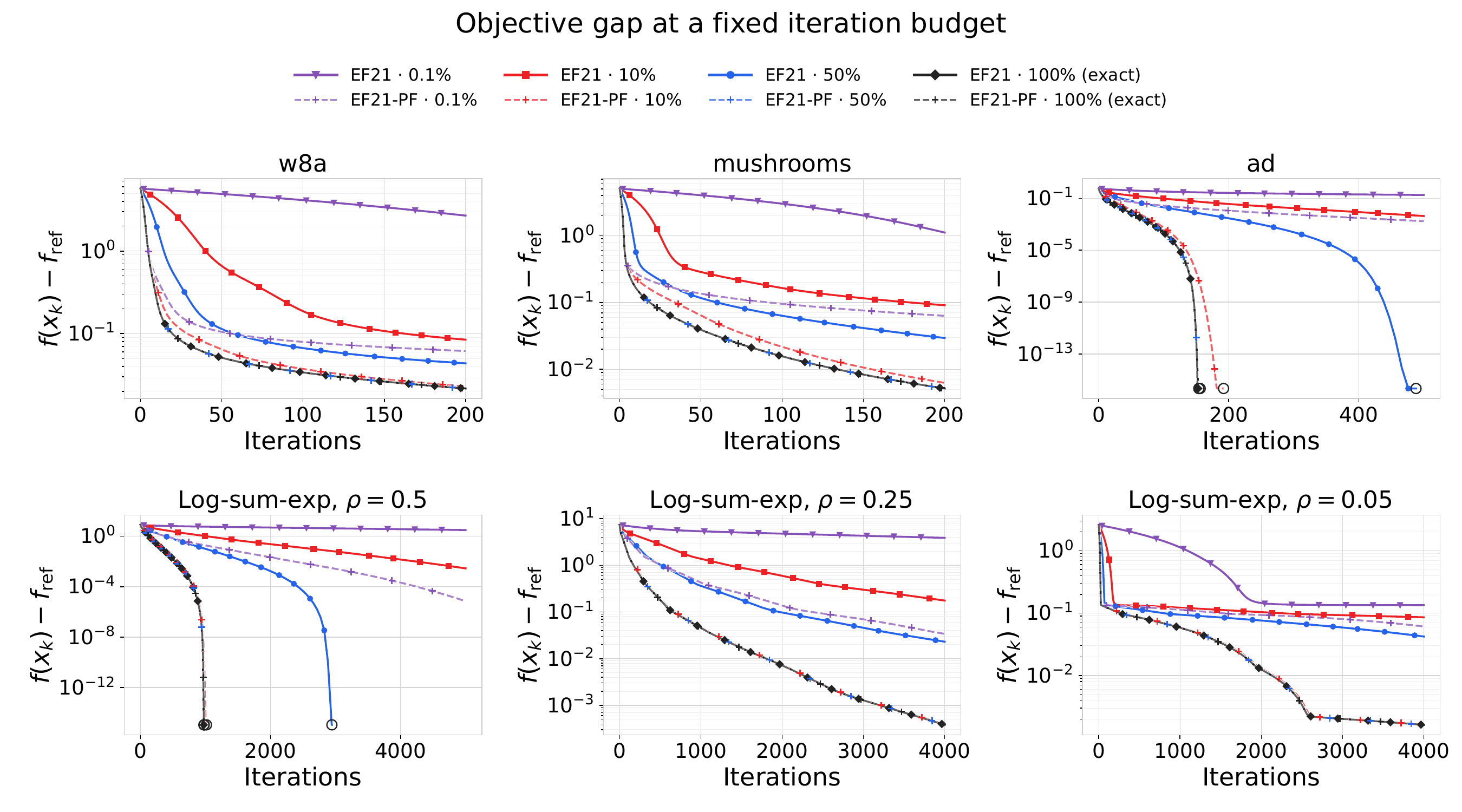}
\caption{Objective gap for a single tracker on logistic regression (top)
and log-sum-exp (bottom). Open circles mark runs that reach
$\|\nabla f(x_k)\|_2\le10^{-12}$.}
\label{fig:exp-single-compression-gap}
\end{figure}

\smartparagraph{Compression of a single Hessian tracker.}
Figure~\ref{fig:exp-single-compression-gap} shows how the objective gap
varies with retention. For log-sum-exp with $\rho=0.05$, EF21-PF attains
almost the same gap after $4\,000$ iterations at $10\%$, $50\%$ and $100\%$
retention ($0.001625$, $0.001616$ and $0.001615$). The EF21 gaps are
$0.086$, $0.042$ and $0.0016$, respectively. At $0.1\%$ retention,
EF21 has its largest final gap on each of the six problems.

We now assemble the Hessian at every retention level, including $100\%$.
EF21 first tests whether it can use Cholesky factorization and otherwise
computes the PSD projection and solves the shifted system by
eigendecomposition. \imad{In Section~\ref{sec:exp-controlled-comparison},
we always compute the projection explicitly for EF21.} EF21-PF uses the symmetric part of the tracker
and the shift $at_k+\delta_k$.

For each problem, retention level and method, we select the pair giving
the smallest final objective under the limits in Table~\ref{tab:exp-problems}
over the grid
\[
 \beta\in\{0.1,0.2,\ldots,0.9\},\qquad
 a/\sqrt{S_\beta}\in\{1.01,1.05,2,6\}.
\]
The selected ratio is $1.01$ throughout. Table~\ref{tab:exp-compression-beta}
gives $\beta$ for EF21. EF21-PF uses $\beta=0.1$, with ties to numerical
precision in some cases.

\ifdefined\SectionFourPreview\clearpage\fi

\begin{table}[t]
\centering\small
\caption{CPU time ratios, EF21/EF21-PF, to reach~\eqref{eq:experimental-gradient-target}
with assembled Hessians and the parameters of
Figure~\ref{fig:exp-single-compression-gap}. All runs reached the target.
Iteration limits were $10^7$ at $0.1\%$ and $10^8$ otherwise.}
\label{tab:exp-single-compression-cpu}
\smallskip
\begin{tabular*}{\linewidth}{@{\extracolsep{\fill}}lrrrr@{}}
\toprule
& \multicolumn{4}{c}{Retention} \\
\cmidrule(l){2-5}
Problem & $0.1\%$ & $10\%$ & $50\%$ & $100\%$ \\
\midrule
\texttt{w8a} & 35.51 & 14.43 & 3.47 & 1.17 \\
\texttt{mushrooms} & 25.48 & 14.68 & 3.62 & 1.18 \\
\texttt{ad} & 31.21 & 4.97 & 4.38 & 1.43 \\
Log-sum-exp, $\rho=0.5$ & 29.73 & 10.17 & 3.95 & 1.22 \\
Log-sum-exp, $\rho=0.25$ & 72.36 & 11.86 & 5.19 & 1.54 \\
Log-sum-exp, $\rho=0.05$ & 151.29 & 25.06 & 8.86 & 2.53 \\
\bottomrule
\end{tabular*}
\end{table}

\smartparagraph{CPU time with assembled Hessians.}
EF21-PF reaches the target in less CPU time than EF21 in all $24$
comparisons in Table~\ref{tab:exp-single-compression-cpu}.
On every problem the ratio of EF21 to EF21-PF time increases as
retention decreases. It ranges from $4.97$ to $25.06$ at $10\%$ and from
$25.48$ to $151.29$ at $0.1\%$. On \texttt{mushrooms}, reducing retention
from $100\%$ to $10\%$ raises the time from $2.44$ to $2.55$~s for
EF21-PF and from $2.88$ to $37.43$~s for EF21. Exact updates are fastest
for EF21 on all six problems. These comparisons reflect the selected
parameters and linear solvers. The runs in Table~\ref{tab:exp-solvers}
use Hessian--vector products.

\smartparagraph{Effect of retention on the shift.}
For fixed $\beta$, reducing $K$ increases $q$ and hence
$m=qL/[\beta(1-q)]$ by~\eqref{eq:tk}. By~\eqref{eq:constants},
the sufficient conditions are
\[
 a^2>\frac{\sigma}{3}+\frac{m}{2}\quad\text{for EF21},\qquad
 a^2>\frac{\sigma}{3}\quad\text{for EF21-PF}.
\]
On \texttt{mushrooms}, the selected EF21 coefficient increases from
$12.1$ at $10\%$ retention to $100.6$ at $0.1\%$. This shortens the first
step even though $Z_0=H(x_0)$. For EF21-PF, $a$ is independent of $q$
at the selected ratio and $\delta_0=0$. Subsequent shifts depend on
compression through $\theta_\beta$ and $\delta_k$.

\subsection{Distributed logistic regression}
\label{sec:experiment-distributed}

We permute the observations with seed $0$ and split them among $n$ workers
in blocks $I_i$ whose sizes $N_i=|I_i|$ differ by at most one.
Each $f_i$ is the mean logistic loss on $I_i$ plus $(\mu/2)\|x\|_2^2$.
With $p_i=N_i/N$, this gives $f=\sum_i p_i f_i$ as in
Theorem~\ref{thm:distributed}.

\ifdefined\SectionFourPreview\clearpage\fi

\begin{table}[!t]
\centering\small
\caption{Costs to reach~\eqref{eq:experimental-gradient-target} on
\texttt{ad} with eight workers and one coordinator. \imad{Both
EF21 variants use the nominal $q=\sqrt{1-K/d^2}$ at each retention level.}
Entries are medians
over three runs. \imad{The last column gives the range of elapsed times.}}
\label{tab:exp-ad-mpi}
\smallskip
\setlength{\tabcolsep}{3pt}
\renewcommand{\arraystretch}{1.09}
\begin{tabular*}{\linewidth}{@{\extracolsep{\fill}}llrrrrrr@{}}
\toprule
& & \multicolumn{2}{c}{\imad{Per update}} & \multicolumn{4}{c}{\imad{To the gradient target}}\\
\cmidrule(lr){3-4}\cmidrule(l){5-8}
Retention & Method & \imad{Matrix (MiB)} & \imad{MPI (ms)} & Iterations & MPI (s) & Elapsed (s) & \imad{Range (s)}\\
\midrule
$0.1\%$ & EF21 & \imad{0.186} & \imad{0.85} & 18\,104 & 15.46 & 10\,297.8 & \imad{[9\,375.2--11\,497.7]}\\
 & EF21-PF & \imad{0.187} & \imad{0.352} & 1\,715 & 0.66 & 728.0 & \imad{[720.2--938.7]}\\
\midrule
$10\%$ & EF21 & \imad{2.04} & \imad{11.1} & 1\,108 & 12.38 & 289.3 & \imad{[275.8--292.8]}\\
 & EF21-PF & \imad{2.04} & \imad{6.53} & 145 & 1.02 & 25.8 & \imad{[24.6--27.6]}\\
\midrule
$50\%$ & EF21 & \imad{2.04} & \imad{8.06} & 400 & 3.30 & 90.0 & \imad{[89.6--91.3]}\\
 & EF21-PF & \imad{2.04} & \imad{7.91} & 134 & 1.14 & 26.1 & \imad{[25.2--27.0]}\\
\midrule
$100\%$ & EF21 & \imad{74.1} & \imad{72.4} & 134 & 9.79 & 40.8 & \imad{[39.3--42.5]}\\
 & EF21-PF & \imad{74.1} & \imad{64.5} & 134 & 8.72 & 33.7 & \imad{[29.6--34.3]}\\
\bottomrule
\end{tabular*}
\par\smallskip
\begin{minipage}{\linewidth}\footnotesize
\imad{Per-update costs exclude initialization. The totals include it.}
Estimated MPI time includes iterate delivery and the interval
from response readiness to receipt.
\end{minipage}
\end{table}

\begin{figure}[t]
\centering
\includegraphics[width=\linewidth,trim=0bp 382bp 0bp 45bp,clip]{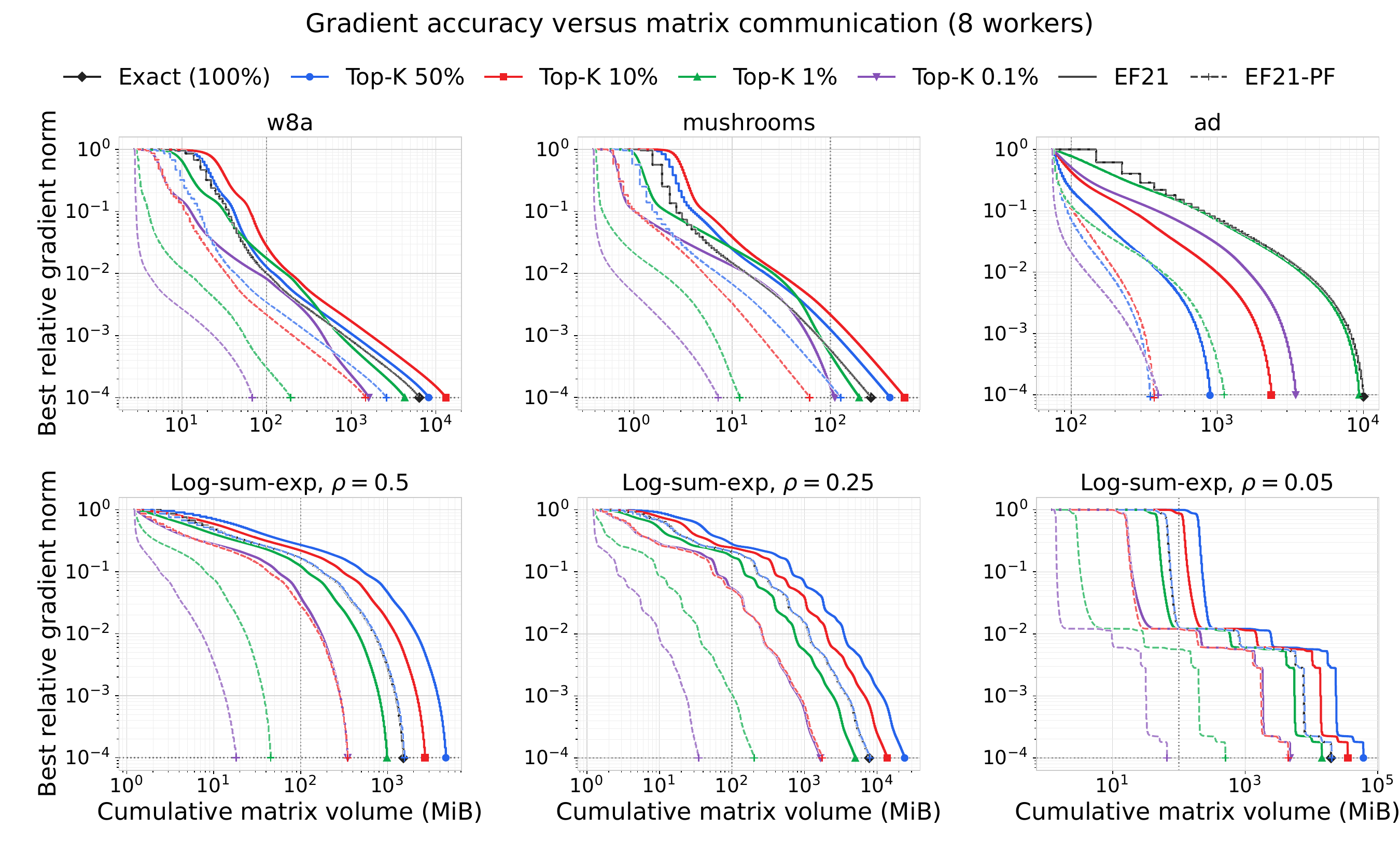}\par
\nointerlineskip
\includegraphics[width=\linewidth,trim=0bp 24bp 0bp 739bp,clip]{New_figures/gradient_matrix_budget_8w.pdf}
\caption{Best relative gradient norm attained for a given cumulative
matrix volume with eight workers (median over three runs). The volume
includes values, indices and headers sent to the coordinator from
initialization onward. It excludes gradients, iterates and scalar errors.
Dotted lines mark~\eqref{eq:experimental-gradient-target} and $100$~MiB.}
\label{fig:exp-mpi-gradient-budget}
\end{figure}

\smartparagraph{Communication with eight workers.}
On \texttt{ad}, EF21-PF takes less time than EF21 at all four retention
levels (Table~\ref{tab:exp-ad-mpi}). Reducing retention from $100\%$ to
$50\%$ preserves its $134$ iterations while reducing estimated communication
time from $8.72$ to $1.14$~s and elapsed time from $33.7$ to $26.1$~s. For EF21 the same change
reduces cumulative matrix traffic from $10\,007$ to $891$~MiB, but
increases the iteration count from $134$ to $400$.
\imad{At $0.1\%$, EF21-PF sends $0.187$~MiB of matrix data per update
and the estimated MPI time falls to $0.352$~ms per update. It needs $1\,715$
iterations and $728$~s, compared with $145$ iterations and $25.8$~s
at $10\%$ retention.}

Each worker in Algorithm~\ref{alg:RNAdistributed} starts from its exact
local Hessian and sends a gradient and a compressed Hessian correction
at each subsequent iteration. EF21-PF also requires one scalar error
norm per worker for~\eqref{eq:distributed-shift}. Applying
\eqref{eq:experimental-row-norm-bound} on each block gives $\sum_i p_i L_i=L$.
For common $K$, $q_i=q=\sqrt{1-K/d^2}$ and $\overline m=qL/(\theta-q)$.
We take $\theta=\theta_\beta$, $a=1.01\sqrt{S_\beta}$ and $\beta$ from
Table~\ref{tab:exp-compression-beta} for EF21 or $0.1$ for EF21-PF.

On \texttt{ad}, each local feature Gram matrix has at most $55\,817$
possible nonzeros. At $10\%$ and $50\%$, $K\ge242\,737$, so all nonzero
corrections fit. Sending them takes $2.04$~MiB per update compared
with $74.1$~MiB at $100\%$, excluding initialization. The nominal $q$
gives EF21 different coefficients ($8.44$ and $3.03$) at $10\%$ and $50\%$.
\imad{The two budgets therefore give different iteration
counts even though both preserve the full correction.}

On \texttt{mushrooms}, EF21-PF at $0.1\%$ sends about $1/36$ of the matrix
data sent at $100\%$ ($7.2$ versus $259$~MiB), while the iteration count
rises from $670$ to $6\,128$ (Figure~\ref{fig:exp-mpi-gradient-budget}).
For EF21 the volume falls from $259$ to $111$~MiB, but the iteration
count rises from $670$ to $99\,470$ and elapsed time from $1.55$ to $362$~s.

\imad{For EF21-PF on \texttt{mushrooms}, sending
one iterate and receiving one gradient per worker adds
$2\times 8\times112\times8$ bytes per iteration in double precision.
Including these vectors gives about $91$~MiB at $0.1\%$ retention
and $268$~MiB at $100\%$, a reduction by a factor of about three.
This estimate counts one copy per recipient and excludes scalar
errors and vector headers.}

\imad{%
\smartparagraph{Heterogeneous compression.}
On \texttt{mushrooms}, we fix the data partition for each $n$ and compare
a uniform budget $K_i=690$ with alternating budgets of $126$ and
$1\,255$ entries per worker (mean $690.5$). In both cases,
$q=\sqrt{1-126/d^2}$ bounds all $q_i$ in Assumption~\ref{ass:local-assumptions},
so we use the same $a\simeq32.2276$ and $\theta\simeq0.9994965$.
\par}

\begin{table}[!htbp]
\centering\small
\imad{%
\caption{Communication over $200$ iterations of EF21 with scalar memory on
\texttt{mushrooms} (medians over three runs). Totals include both directions
from initialization to the stop message.}
\label{tab:exp-heterogeneous}
\smallskip
\begin{tabular*}{\linewidth}{@{\extracolsep{\fill}}lrrrrrr@{}}
\toprule
Number of workers & 2 & 4 & 8 & 16 & 32 & 64 \\
\midrule
Uniform (MiB)       & 3.46 & 6.91 & 13.86 & 27.74 & 55.48 & 110.97 \\
Heterogeneous (MiB) & 3.27 & 6.58 & 13.17 & 26.31 & 52.58 & 105.26 \\
Reduction & $5.37\%$ & $4.77\%$ & $5.03\%$ & $5.14\%$ & $5.23\%$ & $5.14\%$ \\
\bottomrule
\end{tabular*}\par}
\end{table}

\imad{For the heterogeneous profile and its uniform control, EF21 with memory
ends at the same gap to three decimal places ($0.256$) at each worker
count from two to $64$. Over the $200$ steps the heterogeneous profile
sends about $5\%$ fewer bytes at each count
(Table~\ref{tab:exp-heterogeneous}).}

\ifdefined\SectionFourPreview\clearpage\fi

\begin{table}[!htbp]
\centering\small
\caption{Median elapsed time in seconds over three runs on \texttt{ad}
with eight workers and relative gradient tolerance $10^{-8}$.
\imad{Both EF21 variants use $q=0$ because all nonzero corrections
fit at each retention level. The different tolerances and choices of $q$
preclude a direct timing comparison with Table~\ref{tab:exp-ad-mpi}.} The same
exact-Hessian Newton result is used at each retention level.}
\label{tab:exp-ad-pacgr}
\smallskip
\begin{tabular*}{\linewidth}{@{\extracolsep{\fill}}lrrrr@{}}
\toprule
Top-$K$ & EF21 & EF21-PF & PACGR-Newton & Newton, exact Hessian \\
\midrule
$10\%$ & 18.12 & 16.89 & 40.75 & 66.80 \\
$50\%$ & 18.69 & 12.96 & 42.30 & 66.80 \\
$100\%$ & 23.68 & 21.87 & 39.39 & 66.80 \\
\bottomrule
\end{tabular*}
\end{table}

\begin{figure}[!htbp]
\centering
\includegraphics[width=.716\linewidth,trim=202bp 1127.4bp 196bp 64bp,clip]{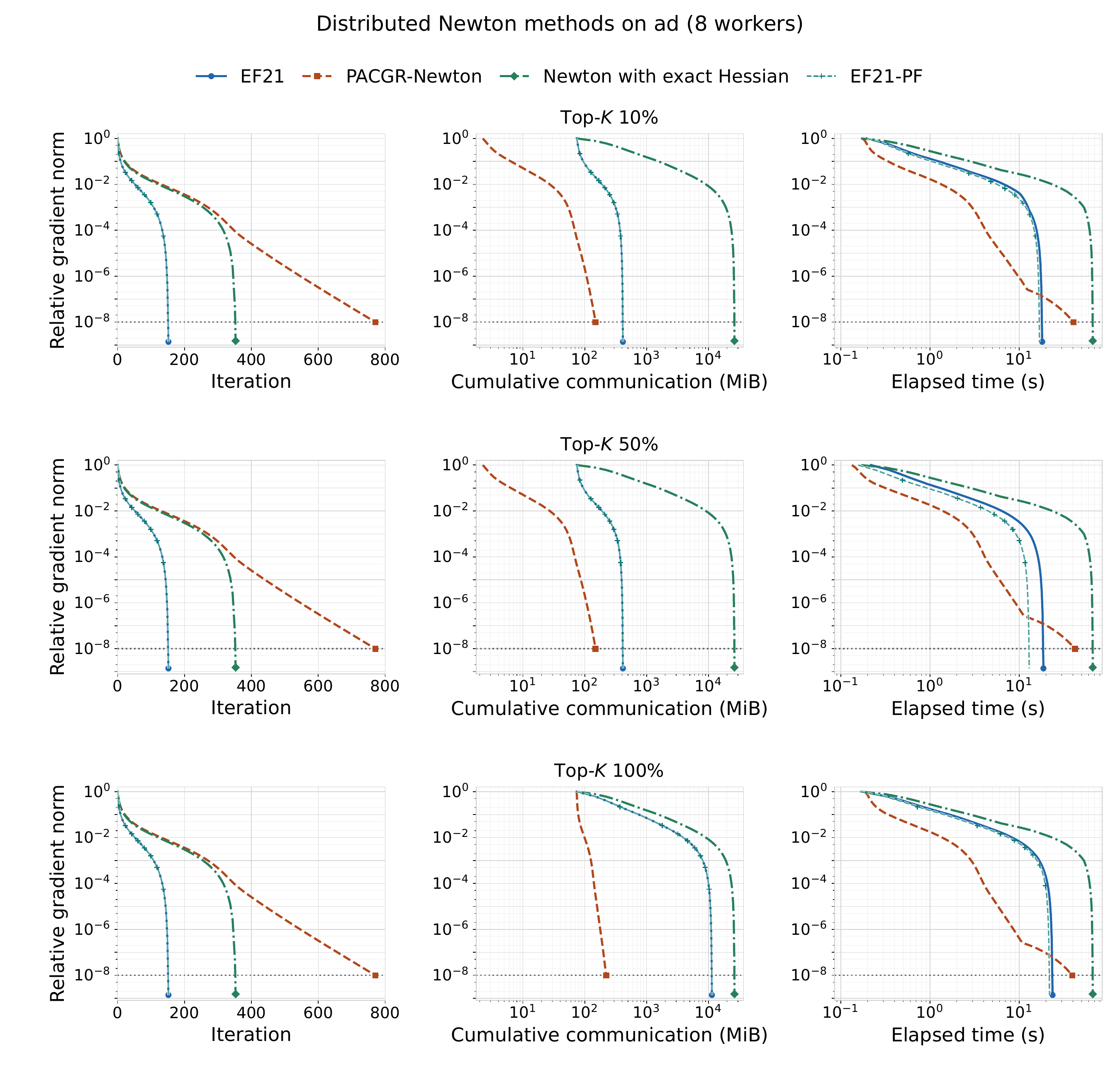}\par
\nointerlineskip
\includegraphics[width=\linewidth,trim=40bp 388.4bp 1bp 494bp,clip]{New_figures/distributed_ad_gradient_8w.pdf}
\caption{Relative gradient norm on \texttt{ad} at $50\%$ retention.
Coordinates are medians over three runs at each recorded iteration.
Communication includes traffic in both directions. The dotted line
marks $10^{-8}$. The two EF21 curves overlap in the first two panels.}
\label{fig:exp-ad-pacgr-convergence}
\end{figure}

\smartparagraph{Comparison with PACGR-Newton.}
On \texttt{ad} with eight workers, both EF21 variants reach the tighter
relative gradient tolerance $10^{-8}$ in $152$ iterations, compared
with $771$ for PACGR-Newton and $353$ for Newton with the exact Hessian.
Both variants also take less elapsed time at all three retention levels
(Table~\ref{tab:exp-ad-pacgr}).

All four methods run on one node and use $L\simeq5.954285$ from
\eqref{eq:experimental-row-norm-bound} and conjugate gradients with a
sparse LU fallback. Including the ridge diagonal, each local Hessian
has at most $56\,006$ possible nonzeros. All three retention levels
therefore permit exact updates. Here both EF21 variants take $q=0$ on
this support, $\theta=0.1$ and $a=1.01\sqrt{L/6}$.
Table~\ref{tab:exp-ad-mpi} uses the nominal $q$.
In particular, the two EF21 variants produce the same iterates in exact
arithmetic at each retention level.

PACGR-Newton starts with zero local estimates before the initial Hessian
update. \imad{We use the periodic variant of \citet{ZhangEtAl2024} with an
update every $d=1\,558$ iterations and $M=L$ in the base shift
$\sqrt{M\|\nabla f(x_k)\|_2}$. Both EF21 variants use $a^2\simeq0.1700L$.}

PACGR-Newton reaches the target before its next Hessian update.
At $10\%$ and $50\%$ retention, it exchanges $149.73$~MiB in total,
compared with $413.93$~MiB for each EF21 variant. The communication
totals and elapsed times include the final stop message.

The right panel of Figure~\ref{fig:exp-ad-pacgr-convergence} illustrates
how the comparison depends on the required accuracy. At $50\%$ retention,
PACGR-Newton initially reduces the relative gradient norm faster in
elapsed time. The two EF21 curves then fall sharply. EF21 and EF21-PF
reach $10^{-8}$ in $18.69$ and $12.96$~s, respectively, compared with
$42.30$~s for PACGR-Newton and $66.80$~s for Newton with the exact Hessian.
\imad{PACGR-Newton takes $3.26$ times as long as EF21-PF, while
EF21-PF exchanges $2.76$ times as many bytes.}

\FloatBarrier

\imad{%
\subsection{Effect of the regularization coefficient with four workers}
\label{sec:exp-controlled-comparison}

On \texttt{ad}, all nonzero corrections fit the budgets in
Table~\ref{tab:exp-ad-pacgr}. We now use \texttt{mushrooms} at $10\%$
retention. We permute the rows with seed $0$ and assign $2\,031$
observations to each of four workers. As in
Algorithm~\ref{alg:RNAdistributed}, we use scalar memory, start with
exact Hessians and update the trackers at every iteration.

For the compressed updates, we keep the $K=1\,255$ entries of largest
magnitude, break ties by increasing row-major index and symmetrize the
correction. With $L\simeq9.26013$ from~\eqref{eq:experimental-row-norm-bound},
$q=\sqrt{1-K/d^2}$ and $\theta=(1+2q)/3$, we use
\[
 \overline m=\frac{qL}{\theta-q},\qquad
 a_{\rm P}=1.01\sqrt{L/6+\overline m/2}\simeq16.2292,\qquad
 a_{\rm F}=1.01\sqrt{L/6}\simeq1.2547.
\]
Definition~\ref{def:distributed} allows $a_{\rm P}$ for both variants
and $a_{\rm F}$ for EF21-PF. For exact updates we keep $a_{\rm F}$ and
the same $\theta$ and send all nonzero entries of each correction.
\par}

\begin{table}[!htbp]
\centering\small
\imad{%
\caption{Cost to reach a relative gradient norm of $10^{-3}$ on
\texttt{mushrooms} with scalar memory. Times are medians and ranges
over three runs. One Toubkal core simulates all four workers.}
\label{tab:exp-matched}
\smallskip
\setlength{\tabcolsep}{2.5pt}
\renewcommand{\arraystretch}{1.12}
\begin{tabular*}{\linewidth}{@{\extracolsep{\fill}}lcrrrrrrr@{}}
\toprule
Method & $a$ & Solves & $N_H$ & \shortstack{Compression\\error} &
\shortstack{Up\\(MiB)} & \shortstack{Down\\(MiB)} &
Median (s) & Range (s)\\
\midrule
Exact   & $a_{\rm F}$ & 217 & 218 & 0.000 & 61.48 & 0.75 & 1.191 & [1.188--1.196]\\
\midrule
EF21    & $a_{\rm P}$ & 2\,385 & 2\,386 & 0.627 & 145.45 & 8.16 & 17.290 & [17.262--17.300]\\
EF21-PF & $a_{\rm P}$ & 2\,385 & 2\,386 & 0.624 & 145.52 & 8.16 & 14.204 & [14.173--14.213]\\
EF21-PF & $a_{\rm F}$ & 220 & 221 & 0.621 & 13.68 & 0.76 & 1.308 & [1.305--1.312]\\
\bottomrule
\end{tabular*}
\par\smallskip
\begin{minipage}{\linewidth}\footnotesize
$N_H$ counts Hessian evaluations per worker. Compression error
is the largest relative Frobenius error of a nonzero correction before
symmetrization. Up and Down give the total volumes sent to
and from the coordinator, respectively. Times include packing
and exclude network transfer.
\end{minipage}%
}
\end{table}

\imad{At $a_{\rm P}$, both variants take $2\,385$ steps
(Table~\ref{tab:exp-matched}). EF21 reuses the eigendecomposition
for the shifted solve and takes $17.290$~s. EF21-PF uses Cholesky
factorization and takes $14.204$~s.
At the same coefficient $a_{\rm P}$, EF21-PF thus reduces
median computation time by about $18\%$ without changing the step count.

Using the smaller admissible coefficient $a_{\rm F}$
in EF21-PF reduces the step count from $2\,385$ to $220$. Exact updates
take $217$ steps.
The volume sent to the coordinator falls from $61.48$~MiB for exact
updates to $13.68$~MiB for EF21-PF. On one core the time increases
from $1.191$ to $1.308$~s.\par}
\FloatBarrier
\endgroup

%% file: Conclusions.tex
\section{Conclusion and perspectives}
\label{sec:Conclusion}

In this paper, we have presented a distributed regularized Newton
method that combines compressed Hessian tracking with a scalar-memory
regularization rule. The method retains the shifted linear-system
structure of gradient-regularized Newton methods, using either the PSD
projection of an aggregate tracker or its symmetrized and diagonally
shifted estimate. Under convexity of the objective, Lipschitz continuity
of the local Hessians, a bounded initial sublevel set, and pathwise
contractive compression, we established an explicit global
$O(k^{-2})$ objective convergence bound for both variants. The analysis
accommodates heterogeneous objectives and compressors. Local objectives
may be nonconvex, provided their weighted average is convex.

The memory rule bounds the decrease of $t_k$ and yields a Hessian
tracking-error bound proportional to $t_k$. The two variants then share
the global and local convergence arguments. When the Hessian at the
minimizer is positive definite, the iterates converge Q-superlinearly
unless the minimizer is reached in finitely many iterations. With a
fixed positive memory factor, the memory branch is eventually active
at every iteration. Each iteration requires one compressed Hessian
correction and one exact gradient per worker, together with one scalar
error norm for EF21-PF, and one shifted linear solve at the server.
EF21 uses a PSD projection, while EF21-PF uses a diagonal shift.

Several directions remain open. Extending the analysis to compressors
that contract in expectation and to compressed or stochastic gradients
would require controlling both Hessian and gradient errors. Adaptive
choices of the memory factor and regularization coefficient, supported
by global convergence guarantees, could reduce the reliance on
conservative smoothness and compression bounds. The communication
savings also need to be considered alongside Hessian evaluation,
projection, and linear-solve costs. Structured curvature
representations, approximate projections, and inexact linear solves
are therefore promising directions for higher-dimensional problems.
